\documentclass[11pt]{article}
\usepackage[letterpaper,margin=1in]{geometry}
\usepackage[T1]{fontenc}
\usepackage{tgtermes}
\usepackage{newtxtext}
\usepackage{amsmath,amsthm}
\usepackage{newtxmath}
\usepackage{bm}
\usepackage{graphicx}
\usepackage{xcolor}
\usepackage{microtype}
\usepackage{booktabs,longtable,array}
\usepackage{enumitem,placeins,needspace}
\usepackage[font=small,labelfont=bf]{caption}
\usepackage{setspace}
\usepackage[round,authoryear]{natbib}

\usepackage[colorlinks=true,linkcolor=blue!60!black,citecolor=blue!60!black,urlcolor=blue!60!black,hypertexnames=false]{hyperref}

\newtheorem{proposition}{Proposition}
\newtheorem{lemma}{Lemma}
\newtheorem{corollary}{Corollary}

\newcommand{\R}{\mathbb{R}}
\newcommand{\etaP}{\eta^{\mathrm{P}}}
\newcommand{\etaR}{\eta^{\mathrm{R}}}

\setlist{nosep,leftmargin=*}
\graphicspath{{figures/}}
\title{Joint Spaceport Support Network Planning under Uncertain Mission Demand: A Contextual Stochastic Optimization Approach}
\author{Yiran Chen\thanks{Department of Industrial and Operations Engineering, University of Michigan, Ann Arbor, MI 48109, USA. Email: \texttt{yiranc@umich.edu}.}
\and Max Z. Li\thanks{Department of Aerospace Engineering, University of Michigan, Ann Arbor, MI 48109, USA. Email: \texttt{maxzli@umich.edu}.}
\and Siqian Shen\thanks{Department of Industrial and Operations Engineering, University of Michigan, Ann Arbor, MI 48109, USA. Email: \texttt{siqian@umich.edu}.}}
\date{}

\begin{document}
\maketitle

\begin{abstract}
Space launch activity in the United States (U.S.) is growing quickly but unpredictably. Spaceport operators, launch providers, and their suppliers must therefore commit launch-site capacity and ground-support logistics months before missions materialize. We study how a centralized planner should jointly select supplier regions, enable transportation lanes, locate new launch sites, and reserve monthly launch capacity under uncertain mission demand. We formulate a two-stage stochastic mixed-integer program in which network and capacity commitments precede demand, and shipments, mission assignments, and completions adapt to the realized annual demand path. To build demand scenarios from a short and nonstationary launch history, we combine a contextual forecast with empirical-residual sample average approximation (ER-SAA) and compare two error sources: in-sample fitted residuals and rolling-origin errors from earlier out-of-sample forecasts. In evaluations on U.S. launch records for 2022--2025, both ER-SAA policies complete more missions at lower net cost than a contextual point-forecast policy and than traditional SAA based on historical demand alone. The rolling-origin policy performs best, largely because its errors retain the tendency of past forecasts to underpredict growth. It also outperforms a deterministic plan built on the same mean demand, which shows that demand variation, and not only its level, shapes capacity commitments. As demand grows, plans first expand capacity at established launch sites, then open new candidate sites as needed. The set of open sites only grows across demand levels, and suppliers are almost always retained, whereas lane choices are reshuffled. Under-planning costs more than over-planning in most cases, although the gap narrows once network capacity binds. Planners are suggested to open launch sites incrementally, treat supplier and lane arrangements as revisable, and lean toward additional capacity reservations while the network still has room to grow.

\end{abstract}

\section{Introduction}
\label{sec:introduction}

Space launch is becoming a routine transportation service rather than a rare event. \citet{faa2026forecast} reports 204 FAA-authorized commercial launch and reentry operations in fiscal year 2025 and forecasts 282 to 507 annual operations by fiscal year 2036. Commercial launches at federal ranges more than quadrupled from 2021 to 2024, stretching the ranges, payload-processing facilities, and staff that support them \citep{gao2025range}. Growth at this pace creates a planning problem that operations managers know well from other capacity-intensive services. Capacity has to be committed before demand is known. A launch site needs range support, processing facilities, and trained crews reserved months ahead, and the materials and prelaunch services that make a vehicle ready must travel from suppliers across the country. If planners commit too little, missions wait or go unserved. If they commit too much, the system pays for capability that sits idle.

Spaceports are becoming a new class of transportation terminals. Like airports and seaports, they combine fixed infrastructure, scarce service capacity, and upstream freight flows that need to arrive before a vehicle departs. Unlike these mature systems, however, the spaceport network is still taking shape. New launch sites are entering service, and demand is growing quickly from a small and volatile base. Launch access is also increasingly sold as a booked service. Spaceflight Industries, for example, describes itself as a one-stop shop that manifests, certifies, and integrates small satellites, and its customers request quotes and book rideshare or dedicated missions against a published launch schedule \citep{spaceflight2025}. Such services aggregate many small payloads into a few launch campaigns, and \citet{hwang2025manifest} show how a space freight forwarder can optimize these manifests by choosing carriers, launch strategies, launch dates, and deployment sequences. A booking, however, does not create the range support, processing capacity, and readiness flows that its launch requires. The resources must be in place at a compatible site before the vehicle flies, and planners therefore make network and capacity decisions before they understand the workload that their decisions will serve.

Three features make these decisions difficult. First, capacity at a launch site is useful only if readiness arrives in time and only for missions whose orbits the site can serve. Simulation studies of ground operations show that processing facilities, range assets, and campaign schedules jointly limit the number of launches a site can support in a year \citep[see, e.g.,][]{levinson2025star,kurela2025capacity}, and \citet{chen2026cdc} model how the timing of assembly, testing, and propellant flows constrains launch operations at existing facilities. Terminal capacity and feeder logistics are therefore coupled through timing and mission compatibility, and planning them separately can leave reserved capacity idle or delivered readiness stranded. Second, the launch record is short and nonstationary. Historical demand captures past variation, but during rapid growth its level lags behind the year being planned. Forecast errors measured on the data used for fitting can then understate the errors that a planner faces on years not yet observed \citep{tashman2000rolling,kannan2025ddsaa}. Third, under-planning and over-planning carry different costs. An unserved mission forfeits its value, whereas an unused reservation costs only its commitment. Scenario-based capacity planning has long priced this trade-off between shortage and excess capacity \citep{eppen1989scenario}, but in a spaceport network the balance shifts once the network itself becomes the bottleneck.

\subsection{Related literature}
\label{sec:literature}

Spaceport network design couples facility location with the missions that each location can serve. \citet{wu2024spaceport} formulate an integer program for spaceport location and mission allocation in the U.S. with a forecast demand total as input, and \citet{wu2024natural} extend this setting to disaster-induced capacity losses through a chance-constrained model. These optimization models, like the manifest model of \citet{hwang2025manifest}, take launch demand or satellite orders as given. Ground-logistics and launch-operation studies explain how support resources limit throughput, mostly through simulation of ground activities, Earth-to-Orbit supply chains, and launch campaigns \citep{ruiz2000simulation,fayez2006eto,levinson2025star,kurela2025capacity}. Because comparing configurations in these studies requires repeated simulation runs, they evaluate given designs rather than optimize them. The broader space logistics literature addresses transportation planning for space exploration, on-orbit servicing, and resupply under uncertainty \citep{ho2014time,sarton2021demand,chen2021rules,ho2024spacelogistics}. Most closely related, \citet{chen2026cdc} develop a two-stage stochastic model for jointly planning launch-support supply chains and launch operations at existing facilities. 

Network optimization provides a representation of the flows and resource dependencies in space logistics. Generalized multicommodity and time-expanded networks track resource transformation, delivery timing, and inventory across mission campaigns \citep{ishimatsu2016network,ho2014time,ho2024spacelogistics}. We adopt flow-balance and lead-time constraints and add fixed-charge network decisions. Our model therefore belongs to strategic facility and supply-chain network design \citep{snyder2006facility,melo2009facility}, and it follows the information structure of stochastic network design with operating recourse \citep{santoso2005supply}. Uncertainty enters aerospace logistics through resource availability and service needs. \citet{sarton2021demand} plan on-orbit servicing with rolling-horizon decisions as service requests arise, and \citet{chen2021rules} integrate decision rules with multistage stochastic programming for resupply under launch-delay uncertainty. Maintenance and spare-parts planning for deep-space habitats uses chance-constrained and distributionally robust models \citep{rozas2024habitats,rozas2026dro}.

Capacity planning under uncertain demand also raises the question of how much adaptivity and risk aversion a model needs. \citet{yu2025value} compare two-stage and multistage risk-averse stochastic integer programs for capacity planning, bound the gap between their optimal values under expected conditional risk measures, and find that this gap grows with demand variances and shrinks with risk aversion. Their results help identify when committing capacity up front loses little, and our setting, in which the planner fixes an annual network and its monthly reservations on a single date, is of a two-stage type. Our demand model draws on contextual stochastic optimization, which conditions uncertainty on information observed before the decision \citep{bertsimas2020predictive,sadana2025survey}, and on empirical-residual sample average approximation (ER-SAA), which builds scenarios by adding empirical residuals to a point forecast \citep{kannan2025ddsaa}. We adapt ER-SAA to annual demand paths with a short and nonstationary history, a setting in which the choice between fitted and out-of-sample errors changes the resulting plans.

\subsection{Approach and main findings}
\label{sec:intro-approach}

We study these decisions from the perspective of a centralized planner who coordinates launch-support resources across launch providers, their suppliers, and launch sites. Before demand is known, the planner selects suppliers and transportation lanes, opens candidate launch sites, and reserves monthly launch capacity. After demand is realized, the planner assigns missions to compatible sites, where each completion needs both reserved capacity and timely delivery of readiness, an aggregate of material and prelaunch support. We formulate this problem as a two-stage stochastic mixed-integer program. To represent demand, we pair a contextual forecast, which captures trend, seasonality, and recent activity, with ER-SAA. We compare two sources of historical errors. Fitted residuals (FR) measure how well the current predictor fits past years, whereas rolling-origin errors (RO) measure how well the forecasts made at the time performed on years not yet observed. We show analytically that our ER-SAA construction reproduces the annual error level of each historical year exactly, and thus the two error sources differ in their planning demand only through the annual levels. We also show that a plan built for the scenario mean underestimates the operating cost of every network it considers.

\subsection{Contributions and organization}
\label{sec:intro-contributions}

Our contributions are threefold. First, we formulate a joint launch-support model that links supplier and lane selection, candidate-site activation, and monthly capacity commitments through mission compatibility and time-indexed readiness flows. We extend it to a two-stage stochastic program that separates advance network choices from demand-dependent operations. Relative to \citet{chen2026cdc}, it adds supplier and candidate-site selection, mission-class compatibility, and contextual demand scenarios. Second, we adapt contextual ER-SAA to annual demand paths with a short history and show how the choice between fitted-residual and rolling-origin errors changes capacity commitments and realized performance. We characterize the resulting scenarios analytically, which explains why the two error sources lead to different commitments. Third, we characterize how the network and its economics respond to demand growth, planning--realization mismatch, upstream throughput, and cost parameters, and we translate these responses into guidance for planners.

These results matter beyond the launch setting. The model treats a spaceport network as a transportation system whose terminal capacity and feeder logistics need to be committed jointly, and our findings show that the two layers respond differently to growth. Terminals expand cumulatively, whereas feeder lanes are reconfigured. The scenario construction also offers a practical template for planning problems with nonstationary demand and a short history, a situation common to emerging modes such as advanced air mobility and autonomous freight. 

The remainder of the paper is organized as follows. Section~\ref{sec:problem} formulates the deterministic joint planning model. Section~\ref{sec:model} extends it to a two-stage stochastic program and establishes structural properties of the operating recourse. Section~\ref{sec:contextual} formulates the contextual stochastic optimization problem, constructs its ER-SAA demand scenarios, and characterizes what these scenarios preserve. Section~\ref{sec:design} reports the numerical results, and Section~\ref{sec:conclusion} concludes the work and discusses future research directions. The Appendix provides data details, additional experiments, and supporting tables.

\section{Deterministic Models for Launch-Support Planning}
\label{sec:problem}

Completing a mission requires two resources: launch capacity at a compatible site and readiness delivered in time to use that capacity. We first formulate the joint planning problem for a given annual demand trajectory. This formulation establishes the resource and timing relationships that also hold under uncertain demand. 

\subsection{System and planning perspective}

We represent material supply, assembly, testing, and propellant support by an aggregate quantity, termed readiness. Supplier regions represent geographically aggregated sources of this support, and transportation lanes connect them to established and candidate launch sites. We model transportation with distance-based lead times. At this aggregate level, readiness from different suppliers is interchangeable, such that one unit supports one launch-equivalent unit of any compatible mission at the receiving site. This representation retains the supply and delivery relationships in ground-logistics models \citep{fayez2006eto} while allowing us to optimize the annual support network jointly with monthly reservations.

\begin{figure}[htbp!]
\centering
\includegraphics[width=0.8\textwidth]{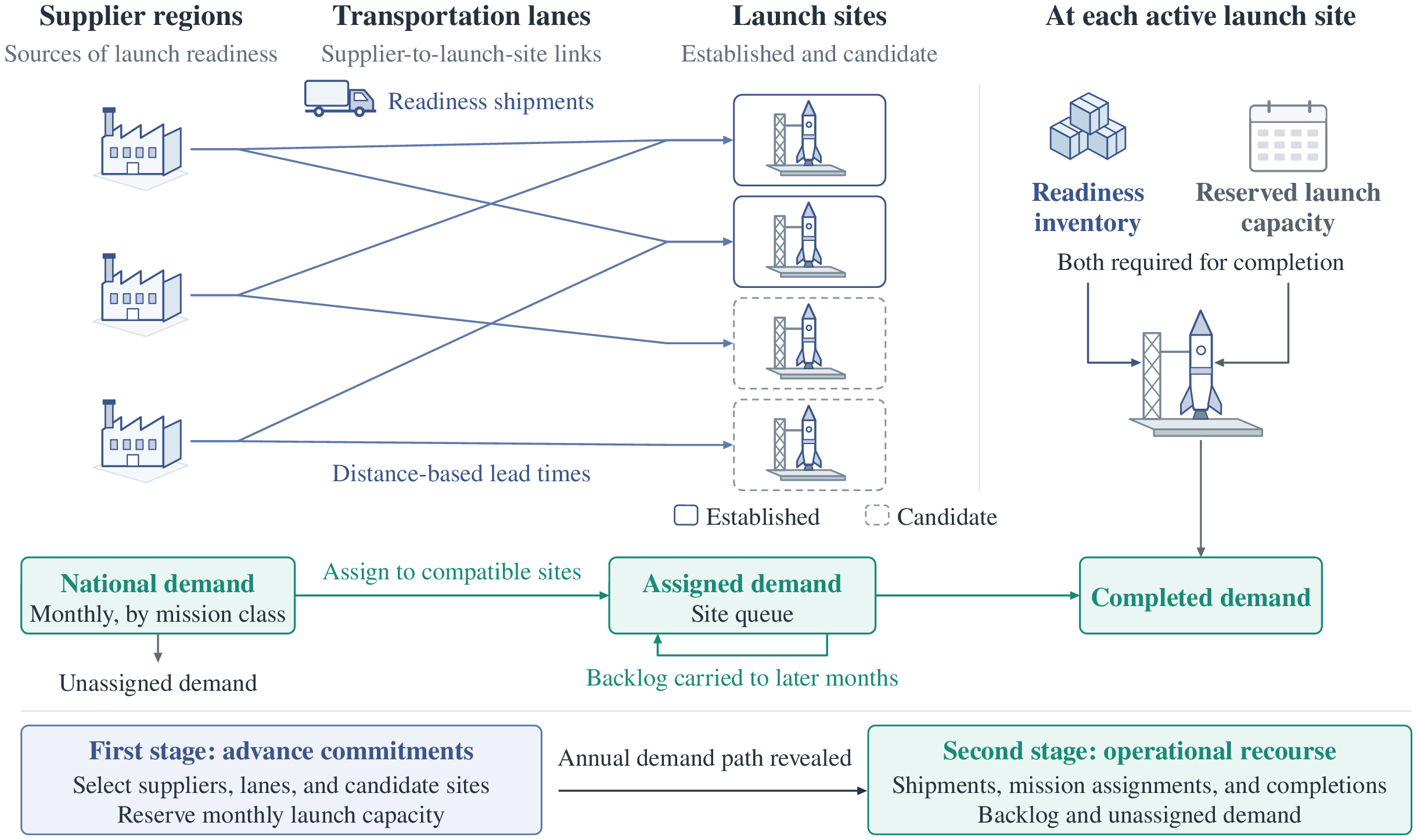}
\caption{Launch-support network and planning decisions. The lower band shows the decision timing of the stochastic extension in Section~\ref{sec:model}.}
\label{fig:system-framework}
\end{figure}

In our model, demand enters as a national monthly pool indexed by mission class, which represent broad orbital requirements and determine launch-site compatibility as well as mission-dependent values and penalties. The modeled network ends at launch completion, before any subsequent in-space delivery or servicing. The planner assigns each demand to a compatible launch site or records it as unassigned. Assigned demand can be completed immediately or carried as site backlog. Unassigned demand will not enter any site queue. At each site and month, completion consumes both available readiness and reserved launch capacity. Figure~\ref{fig:system-framework} shows this matching and previews the decision timing of the stochastic extension in Section~\ref{sec:model}.

In this problem, a centralized planner balances resource costs against the planning value of completed missions across the modeled network. Note that we define this planner as a modeling abstraction for system-level coordination, not a single launch provider maximizing its own profit. Opening a candidate launch site, supplier region, or transportation lane incurs a fixed activation cost. Each launch site $\ell$ has an exogenous monthly capacity limit $\bar S_\ell$, and the planner selects a reservation $s_{\ell t}$ for each site $\ell$ in month $t$ within that limit. Activation determines which resources are available to the plan, whereas reservations determine how much launch capacity is committed in each month. Monthly reservations represent advance access to launch-site services, including range support, payload-processing facilities, and associated staffing. At federal ranges, payload-processing capacity is limited, and its coordination requires advance scheduling information \citep{gao2025range}. The unit capacity-commitment cost $\kappa_\ell$ represents resource expenditure associated with preparing and maintaining reserved launch-service capability at site $\ell$, whether or not that capability is used. The incremental operating cost $c^L_\ell$ applies only to completed launch demand at each site $\ell$ and excludes resources counted in activation or capacity-commitment costs.

In the U.S., one contract under the Evolved Expendable Launch Vehicle program covered launch-vehicle hardware and production labor. Another funded the maintenance of launch capability, including launch-pad overhead and engineering support \citep{gao2014eelv}. The Air Force paid for this capability separately from hardware to provide timely access to space regardless of payload delays \citep{gao2014eelv}. This distinction motivates our separate, site-dependent availability and execution costs. 

\subsection{Notation}

Let $\mathcal J$, $\mathcal L$, $\mathcal K$, and $\mathcal T=\{1,\ldots,T\}$ index supplier regions, launch sites, mission classes, and months. The established and candidate sites form $\mathcal L^E$ and $\mathcal L^C$, such that $\mathcal L=\mathcal L^E\cup\mathcal L^C$. Here, we take the nonnegative annual demand trajectory $D=(D_{kt},\ k\in\mathcal K,\ t\in\mathcal T)^{\mathrm T}$ as given. We collect network and reservation decisions in $v=(w^{\mathrm T},u^{\mathrm T},z^{\mathrm T},s^{\mathrm T})^{\mathrm T}$ and operating decisions in $o=(a^{\mathrm T},b^{\mathrm T},q^{\mathrm T},h^{\mathrm T},x^{\mathrm T},g^{\mathrm T})^{\mathrm T}$. A shipment dispatched on lane $(j,\ell)$ in month $t$ arrives in month $t+\tau_{j\ell}$, where $\tau_{j\ell}$ is the transportation lead time between supplier region $j$ and launch site $\ell$. The index sets $\mathcal T^{\mathrm{ship}}_{j\ell}$ and $\mathcal J_{\ell t}$ retain, respectively, departures that arrive within the horizon and suppliers with arrivals in month $t$. Table~\ref{tab:notation} summarizes the notation of the deterministic model, and Section~\ref{sec:model} introduces the scenario-based notation in the two-stage stochastic optimization extension.

Demand and resource quantities use \emph{launch-equivalent units}, an aggregate workload measure. Completing one unit of demand consumes one unit of readiness and one unit of reserved capacity. Demand, monthly reservations, and operating flows are continuous quantities in these units, and only the network-activation decisions are binary. Section~\ref{sec:data-network} provides more details about the launch-record counting rule.

\footnotesize
\begin{longtable}{p{0.25\textwidth}p{0.7\textwidth}}
\caption{Notation for the deterministic model.}\label{tab:notation}\\
\toprule
Notation & Definition \\
\midrule
\endfirsthead
\toprule
Notation & Definition \\
\midrule
\endhead
\multicolumn{2}{l}{\textit{Sets and indices}}\\*
$j\in\mathcal J$ & Supplier region.\\
$\ell\in\mathcal L$ & Launch site; $\mathcal L^{E}$ and $\mathcal L^{C}$ denote established and candidate sites.\\
$k\in\mathcal K$ & Mission class.\\
$t\in\mathcal T=\{1,\ldots,T\}$ & Month in the annual horizon.\\
$\mathcal L_k\subseteq\mathcal L$ & launch sites compatible with mission class $k$; $\mathcal K_\ell:=\{k:\ell\in\mathcal L_k\}$.\\
$\mathcal T^{\mathrm{ship}}_{j\ell}$ & Feasible departure months: $\{t\in\mathcal T:t+\tau_{j\ell}\le T\}$.\\
$\mathcal J_{\ell t}$ & Suppliers with a feasible departure arriving in month $t$: $\{j\in\mathcal J:t-\tau_{j\ell}\in\mathcal T^{\mathrm{ship}}_{j\ell}\}$.\\
\addlinespace
\multicolumn{2}{l}{\textit{Parameters}}\\*
$D_{kt}$ & Given demand for mission class $k$ in month $t$.\\
$F^W_\ell,F^U_j,F^Z_{j\ell}$ & Fixed activation costs for launch site $\ell$, supplier $j$, and lane $(j,\ell)$.\\
$\bar S_\ell,\bar H_j,\bar U_{j\ell}$ & Monthly capacities at launch sites, suppliers, and lanes, respectively. Lane capacities derive from the endpoint capacities (Table~\ref{tab:v375-common-parameters}).\\
$\kappa_\ell$ & Unit capacity-commitment cost at site $\ell$, incurred on reserved capacity.\\
$\tau_{j\ell}$ & Transportation lead time, in months, from supplier $j$ to launch site $\ell$.\\
$c^L_\ell,c^X_{j\ell},c^B$ & Incremental launch operating cost, readiness-shipment cost, and monthly backlog holding cost.\\
$R_k,p^U_k,p^T_k$ & Planning value of completed demand, unassigned-demand penalty, and terminal-backlog penalty for mission class $k$.\\
$\bar g_\ell$ & Initial launch-readiness inventory at site $\ell$.\\
\addlinespace
\multicolumn{2}{l}{\textit{First-stage decisions}}\\*
$w_\ell$ & One if launch site $\ell\in\mathcal L$ is active.\\
$u_j$ & One if supplier region $j\in\mathcal J$ is active.\\
$z_{j\ell}$ & One if supplier--launch lane $(j,\ell)\in\mathcal J\times\mathcal L$ is active.\\
$s_{\ell t}$ & Launch capacity reserved at site $\ell\in\mathcal L$ in month $t\in\mathcal T$.\\
\addlinespace
\multicolumn{2}{l}{\textit{Operating decisions}}\\*
$x_{j\ell t}$ & Readiness quantity shipped from supplier $j$ to launch site $\ell$ in departure month $t\in\mathcal T^{\mathrm{ship}}_{j\ell}$.\\
$g_{\ell t}$ & Launch-readiness inventory at site $\ell\in\mathcal L$ after month $t\in\mathcal T$.\\
$a_{k\ell t}$ & Demand for mission class $k$ assigned to launch site $\ell\in\mathcal L_k$ in month $t$.\\
$q_{k\ell t}$ & Demand for mission class $k$ completed at launch site $\ell\in\mathcal L_k$ in month $t$.\\
$h_{k\ell t}$ & Assigned mission backlog at launch site $\ell\in\mathcal L_k$ after month $t$.\\
$b_{kt}$ & Demand for mission class $k\in\mathcal K$ in month $t$ not assigned to any launch site.\\
\bottomrule
\end{longtable}
\normalsize

\subsection{Objective and network decisions}

We first compute the cost of selecting the network and reserving monthly capacity as 
\begin{equation}
C_1(v)= \sum_{\ell\in\mathcal L}F^W_\ell w_\ell
+\sum_{j\in\mathcal J}F^U_j u_j
+\sum_{j\in\mathcal J}\sum_{\ell\in\mathcal L}F^Z_{j\ell}z_{j\ell} +\sum_{\ell\in\mathcal L}\sum_{t\in\mathcal T}\kappa_\ell s_{\ell t}.
\label{eq:commitment-cost}
\end{equation}
The operating net cost includes execution, transportation, and monthly
backlog holding costs, together with unserved-demand penalties on unassigned
demand and terminal backlog, less the planning value of completed missions:
\begin{equation}
\begin{aligned}
  C_2(o) & = \sum_{k\in\mathcal K}\sum_{\ell\in\mathcal L_k}\sum_{t\in\mathcal T}
(c^L_\ell-R_k)q_{k\ell t} 
+\sum_{j\in\mathcal J}\sum_{\ell\in\mathcal L}
\sum_{t\in\mathcal T^{\mathrm{ship}}_{j\ell}}c^X_{j\ell}x_{j\ell t} \\
& +c^B\sum_{k\in\mathcal K}\sum_{\ell\in\mathcal L_k}\sum_{t\in\mathcal T}h_{k\ell t}
+\sum_{k\in\mathcal K}\sum_{t\in\mathcal T}p^U_k b_{kt} +\sum_{k\in\mathcal K}\sum_{\ell\in\mathcal L_k}p^T_k h_{k\ell T}.  
\end{aligned}
\label{eq:operating-cost}
\end{equation}
Our model jointly optimizes $v$ and $o$ as follows:
\begin{equation}
\begin{aligned}
\min_{v,o}\quad & C_1(v)+C_2(o)\\
\text{s.t.}\quad & v\in\mathcal V,\\
& o\in\mathcal Y(v;D).
\end{aligned}
\label{eq:deterministic}
\end{equation}
Here, $\mathcal V$ is the feasible set for network and reservation decisions,
and $\mathcal Y(v;D)$ is the set of feasible operating decisions for given $v$ and $D$.
We specify their defining constraints below, beginning with the network constraints in set  $\mathcal V$:
\begin{subequations}
\label{eq:network}
    \begin{align}
& w_\ell =1,
&&\forall \ell\in\mathcal L^E,\label{eq:established-active}\\
& s_{\ell t} \le \bar S_\ell w_\ell,
&&\forall \ell\in\mathcal L,\ t\in\mathcal T,\label{eq:reserve-cap}\\
& z_{j\ell} \le u_j,
&&\forall j\in\mathcal J,\ \ell\in\mathcal L,\label{eq:lane-supplier}\\
& z_{j\ell} \le w_\ell,
&&\forall j\in\mathcal J,\ \ell\in\mathcal L,\label{eq:lane-site}\\
& \sum_{j\in\mathcal J}u_j \ge1, && \label{eq:at-least-one-supplier}\\
& w\in\{0,1\}^{|\mathcal L|},\ \ u\in\{0,1\}^{|\mathcal J|},\ \ z\in\{0,1\}^{|\mathcal J|\times|\mathcal L|},\ \ s\in\R_+^{|\mathcal L|\times T}. &&
\label{eq:first-domain}
\end{align}
\end{subequations}
Constraints~\eqref{eq:established-active} keep the established launch sites in the reference network. Constraints~\eqref{eq:reserve-cap} link reservations to site activation and the monthly launch-capacity limit. Constraints~\eqref{eq:lane-supplier}--\eqref{eq:lane-site} allow a lane to open only if both of its endpoints are active, and Constraint~\eqref{eq:at-least-one-supplier} excludes an empty upstream network. Constraint~\eqref{eq:first-domain} specifies binary activation decisions and nonnegative continuous reservations. Here the reservations represent aggregate monthly launch-completion capacity rather than individual launch dates.

\subsection{Supply--demand matching and resource flows}
Next, we define the constraints in set $\mathcal Y(v;D)$. Mission assignments, completions, and readiness flows satisfy
\begin{subequations}
\label{eq:matching-assignment}
    \begin{align}
& \sum_{\ell\in\mathcal L_k}a_{k\ell t}+b_{kt}=D_{kt},
&&\forall k\in\mathcal K,\ t\in\mathcal T,\label{eq:demand-balance}\\
& a_{k\ell t}\le D_{kt}w_\ell,
&&\forall k\in\mathcal K,\ \ell\in\mathcal L_k,\ t\in\mathcal T,\label{eq:assignment-link}\\
& h_{k\ell,t-1}+a_{k\ell t} =q_{k\ell t}+h_{k\ell t},
&&\forall k\in\mathcal K,\ \ell\in\mathcal L_k,\ t\in\mathcal T,\label{eq:backlog-balance}\\
& \sum_{k\in\mathcal K_\ell}q_{k\ell t}\le s_{\ell t},
&&\forall \ell\in\mathcal L,\ t\in\mathcal T,\label{eq:launch-capacity}\\
& \sum_{\ell\in\mathcal L:\,t\in\mathcal T^{\mathrm{ship}}_{j\ell}}x_{j\ell t}\le \bar H_j u_j,
&&\forall j\in\mathcal J,\ t\in\mathcal T,\label{eq:supplier-capacity}\\
& x_{j\ell t}\le \bar U_{j\ell}z_{j\ell},
&&\forall j\in\mathcal J,\ \ell\in\mathcal L,\ t\in\mathcal T^{\mathrm{ship}}_{j\ell},\label{eq:lane-link}\\
& g_{\ell,t-1}+\sum_{j\in\mathcal J_{\ell t}}x_{j\ell,t-\tau_{j\ell}} =\sum_{k\in\mathcal K_\ell}q_{k\ell t}+g_{\ell t},
&&\forall \ell\in\mathcal L,\ t\in\mathcal T,\label{eq:inventory-balance}\\
& h_{k\ell0}=0,
&&\forall k\in\mathcal K,\ \ell\in\mathcal L_k,\label{eq:initial-backlog}\\
& g_{\ell0} =\bar g_\ell,
&&\forall \ell\in\mathcal L,\label{eq:initial-inventory}\\
& a,\ q,\ h,\ b,\ g,\ x \ge 0. && \label{eq:recourse-domain}
\end{align}
\end{subequations}
Constraints~\eqref{eq:demand-balance} assign each national mission-demand unit to a compatible launch site or record it as unassigned. Constraints~\eqref{eq:assignment-link} permit assignments only to active sites. Constraints~\eqref{eq:backlog-balance} carry assigned missions until completion. Constraints~\eqref{eq:launch-capacity} limit completed launch demand by monthly reservations. Constraints~\eqref{eq:supplier-capacity} limit total departures from each selected supplier. Constraints~\eqref{eq:lane-link} permit shipments only on active lanes and bound each shipment by lane capacity. Constraints~\eqref{eq:inventory-balance} state that beginning readiness inventory plus arriving shipments equals launch consumption plus ending inventory. Constraints~\eqref{eq:initial-backlog} and~\eqref{eq:initial-inventory} set initial backlog to zero and initial readiness inventory to $\bar g_\ell$. Constraint~\eqref{eq:recourse-domain} imposes nonnegativity on all operating quantities.

\begin{figure}[htbp!]
\centering
\includegraphics{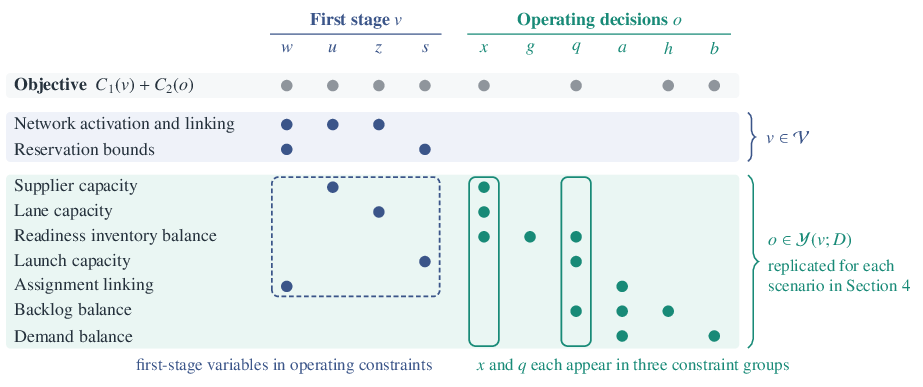}
\caption{Variable--constraint structure of the joint planning model. Columns represent activation ($w,u,z$), reservations ($s$), shipments ($x$), readiness inventory ($g$), completions ($q$), assignments ($a$), backlog ($h$), and unassigned demand ($b$). Dots indicate which variables appear in each row. Domain and initial-condition constraints are omitted.}

\label{fig:model-structure}
\end{figure}

The formulation couples a fixed-charge network-design problem with time-indexed resource flows. Given the network and reservations, all operating decisions are continuous, and the operating problem is a linear program. The complete deterministic problem is a mixed-integer linear program. Constraints~\eqref{eq:established-active}--\eqref{eq:first-domain} define $\mathcal V$, and Constraints~\eqref{eq:demand-balance}--\eqref{eq:recourse-domain} define $\mathcal Y(v;D)$. Figure~\ref{fig:model-structure} shows the decision variables that appear in the objective and in each constraint group.
Because later arrivals cannot support any completion, restricting shipments to departures that arrive within the horizon preserves the optimal value under nonnegative transportation costs. Moreover, since Constraints~\eqref{eq:supplier-capacity} already bound the shipment on each lane by supplier capacity, Constraints~\eqref{eq:lane-link} include only the lane capacity.

\section{Stochastic Programming Model Extension}
\label{sec:model}

The deterministic model treats annual demand as known when the planner selects the network and reservations. In practice, these commitments precede demand realization \citep{gao2014eelv,gao2025range}. In the stochastic optimization model, we keep the same physical constraints and separate advance decisions from demand-dependent operations.

\subsection{Modeling demand uncertainty}

Different uncertainty models answer different planning questions. Chance constraints limit the probability of an unacceptable outcome \citep{wu2024natural}, robust optimization protects against worst-case realizations \citep{bental2009robust}, and multistage models let decisions depend on sequentially revealed information \citep{chen2021rules,yu2025value}. Our question is the economic performance of an annual network and monthly reservations that are selected before mission demand is known, and we use a risk-neutral two-stage stochastic program in which the first stage fixes the commitments and the second stage allocates the available resources to realized demand. Rather than imposing a separate service target, the objective prices unserved demand through penalties and balances these penalties against completion value and resource costs \citep{santoso2005supply,shapiro2021stochastic}. Each second-stage problem observes the full annual demand path, and the recourse problem therefore assesses an annual plan rather than prescribing a monthly online schedule.

\subsection{First-stage decisions, operational recourse, and finite-scenario formulation}

Let $\widetilde D=(\widetilde D_{kt},\ k\in\mathcal K,\ t\in\mathcal T)^{\mathrm T}$ be a nonnegative random annual demand trajectory with finite mean. The first-stage vector $v\in\mathcal V$ contains the same supplier, lane, launch-site, and reservation decisions as in Section~\ref{sec:problem}. For a random trajectory $\widetilde D$, the optimal operating net cost is also random and equals
\begin{equation}
\Phi(v;\widetilde D)=\min_{o\in\mathcal Y(v;\widetilde D)} C_2(o).
\label{eq:recourse-objective}
\end{equation}
For each realization $D$ of $\widetilde D$, $\Phi(v;D)$ is the optimal operating net cost of the model in Section~\ref{sec:problem}. We formulate the stochastic network planning problem as: 
\begin{equation}
\begin{aligned}
\min_v\quad & C_1(v)+\mathbb E_{\mathbb P_{\widetilde D}}\bigl[\Phi(v;\widetilde D)\bigr]\\
\text{s.t.}\quad & v\in\mathcal V,
\end{aligned}
\label{eq:stochastic-expectation}
\end{equation}
where $\mathbb P_{\widetilde D}$ represents the probability distribution of the random variable $\widetilde D$. The network and all monthly reservations are common to every demand realization. Shipments, inventories, assignments, completions, and backlog adapt to each realized annual demand scenario.

For every feasible commitment vector, assigning all demand to the unassigned category and setting shipments and completions to zero gives feasible recourse. For any finite demand path, the capacity constraints bound shipments and completions, while demand and flow balances bound assignments, backlog, and inventory. Because mean demand is finite, the expected operating value is also finite. The stochastic program therefore has relatively complete recourse \citep{shapiro2021stochastic}.

For annual demand scenarios $D^r$, $r\in\mathcal R$, with probabilities $p_r\geq0$, the extended formulation is 
\begin{equation}
\begin{aligned}
\min_{v,\{o^r\}_{r\in\mathcal R}}\quad
& C_1(v)+\sum_{r\in\mathcal R}p_r C_2(o^r)\\
\text{s.t.}\quad &v\in\mathcal V,\\
&o^r\in\mathcal Y(v;D^r),\qquad r\in\mathcal R.
\end{aligned}
\label{eq:master}
\end{equation}
For each scenario, the operating vector $o^r$ satisfies the operating constraints of Section~\ref{sec:problem} with $D=D^r$. Only the operating variables carry a scenario index, and the single first-stage vector $v$ enforces nonanticipativity of the advance commitments. Model \eqref{eq:master} is a mixed-integer linear program. With a single demand path, it reduces to \eqref{eq:deterministic}. Solving it with the realized demand before choosing $v$ yields the perfect-information benchmark. Section~\ref{sec:contextual} constructs the planning scenarios using contextual forecasting and ER-SAA\@.

\subsection{Recourse properties}
We examine the following properties in the resource solutions under certain parameter assumptions. First, under a mild ordering of the recourse penalties, terminal backlog never appears in an optimal recourse solution.
\begin{proposition}[Terminal backlog]
\label{prop:terminal-backlog}
Suppose $p^T_k\ge p^U_k$ for every mission class $k$ and $c^B>0$. Then every optimal recourse solution has no terminal backlog.
\end{proposition}
\begin{proof}[Proof of Proposition~\ref{prop:terminal-backlog}.]
Suppose that an optimal recourse solution has $h_{k\ell T}>0$ for some $k$ and $\ell$. Let $t$ be the first month of the last run of months in which $h_{k\ell s}>0$. The backlog in month $t-1$ is zero, and the backlog in month $t$ comes from demand assigned in month $t$. Let $\delta=\min_{s=t,\ldots,T}h_{k\ell s}>0$. Then $\delta\le h_{k\ell t}\le a_{k\ell t}$. We can reduce $a_{k\ell t}$ by $\delta$, increase $b_{kt}$ by $\delta$, and reduce $h_{k\ell s}$ by $\delta$ for $s=t,\ldots,T$. The values of completions, shipments, inventories, and reservations do not change, and all constraints still hold. Thus, we create another feasible solution with its objective value decreased by $\delta\,[p^T_k+c^B(T-t+1)-p^U_k]>0$ from the previous, which contradicts the fact that the previous is an optimal solution. This completes the proof.
\end{proof}

\begin{corollary}[Terminal penalty]
\label{cor:terminal}
Suppose $p^T_k\ge p^U_k$ for every $k\in\mathcal K$ and $c^B>0$. For every $v\in\mathcal V$ and every nonnegative demand path $D$, adding the equalities $h_{k\ell T}=0$, $k\in\mathcal K$, $\ell\in\mathcal L_k$, to $\mathcal Y(v;D)$ leaves $\Phi(v;D)$ unchanged, and $\Phi(v;D)$ is the same for every such choice of $p^T$. Consequently, \eqref{eq:stochastic-expectation} and \eqref{eq:master} have the same optimal values and optimal first-stage solutions for every such choice of $p^T$.
\end{corollary}
\begin{proof}[Proof of Corollary~\ref{cor:terminal}.]
Let $\Phi^0(v;D)$ denote the optimal value of the recourse problem with the added equalities, and thus $\Phi(v;D)\le\Phi^0(v;D)$. As argued above, the recourse problem is a feasible linear program with bounded variables, and it has an optimal solution. By Proposition~\ref{prop:terminal-backlog}, this solution has no terminal backlog and is therefore feasible for the restricted problem with the same objective value, which gives $\Phi^0(v;D)\le\Phi(v;D)$. The terminal-penalty term vanishes in the restricted problem, and hence $\Phi^0(v;D)$ does not depend on $p^T$. The last statement follows because $p^T$ enters \eqref{eq:stochastic-expectation} and \eqref{eq:master} only through $\Phi$.
\end{proof}

Proposition~\ref{prop:terminal-backlog} and Corollary~\ref{cor:terminal} serve three purposes. First, they remove a calibration choice. Planners rarely know how much worse a mission left in a year-end site queue is than a mission never assigned, and every terminal penalty at least as large as the unassigned-demand penalty yields the same plans and costs. We therefore set $p^T_k=p^U_k$, and the numerical results in Section~\ref{sec:sensitivity} confirm that doubling $p^T$ leaves optimized recourse costs unchanged. Second, fixing terminal backlog at zero removes $\sum_{k\in\mathcal K}|\mathcal L_k|$ variables from each scenario of \eqref{eq:master}. Third, under the reference penalties, demand that the network cannot complete within the year appears as unassigned demand rather than as a site queue, and the unassigned demand reported in Section~\ref{sec:design} therefore measures all unserved demand. When $p^T_k<p^U_k$ for some $k$, the planner may instead queue missions that cannot be completed, a case that we also examine numerically in Section~\ref{sec:sensitivity}.

The recourse structure also clarifies what a plan solved by the stochastic program gains over a plan from the deterministic counterpart with mean demand. Let $\bar D=\sum_{r\in\mathcal R}p_rD^r$ denote the scenario mean, and let $z^{\mathrm{MV}}$ and $z^{\mathrm{SP}}$ denote the optimal values of \eqref{eq:deterministic} with $D=\bar D$ and of \eqref{eq:master}, respectively. Appendix~\ref{app:proofs} shows a detailed proof of Proposition~\ref{prop:convexity}. 

\begin{proposition}[Planning for mean demand]
\label{prop:convexity}
For every $v\in\mathcal V$, $\Phi(v;\cdot)$ is finite, convex, and piecewise linear on $\R_+^{|\mathcal K|\times T}$. Consequently, (a) $\Phi(v;\bar D)\le\sum_{r\in\mathcal R}p_r\Phi(v;D^r)$ for every $v\in\mathcal V$, (b) $z^{\mathrm{MV}}\le z^{\mathrm{SP}}$, and (c) every first-stage solution $\bar v$ that is optimal for \eqref{eq:deterministic} with $D=\bar D$ satisfies $z^{\mathrm{MV}}=C_1(\bar v)+\Phi(\bar v;\bar D)\le z^{\mathrm{SP}}\le C_1(\bar v)+\sum_{r\in\mathcal R}p_r\Phi(\bar v;D^r)$.
\end{proposition}
A model built for the scenario mean evaluates every candidate network at the mean demand path, and Proposition~\ref{prop:convexity} shows that this evaluation never exceeds the expected operating net cost of the same network. The mean-demand model therefore sees neither the missions lost in high-demand scenarios nor the reservations left idle in low-demand scenarios, and it has no reason to hedge against either. Its optimal value is an optimistic estimate of how its own plan performs on the scenarios, and the gap between the last two terms in~(c) is the value of the stochastic solution \citep{birge1982vss} for the planning sample, which Section~\ref{sec:base-load-results} measures with a mean-demand control.

\section{Contextual Forecasting and ER-SAA}
\label{sec:contextual}

Sample average approximation (SAA) replaces an expected objective with an average over demand scenarios \citep{kleywegt2002saa}. When the scenarios $D^1,\ldots,D^N$ are independent draws from $\mathbb P_{\widetilde D}$, setting $p_r=1/N$ in \eqref{eq:master} gives the standard SAA formulation. In our application, $\mathbb P_{\widetilde D}$ is unknown. For our later traditional SAA benchmark, we construct planning scenarios from historical demand without a forecast for the planning year.

\begin{figure}[htbp!]
\centering
\includegraphics[width=0.8\textwidth]{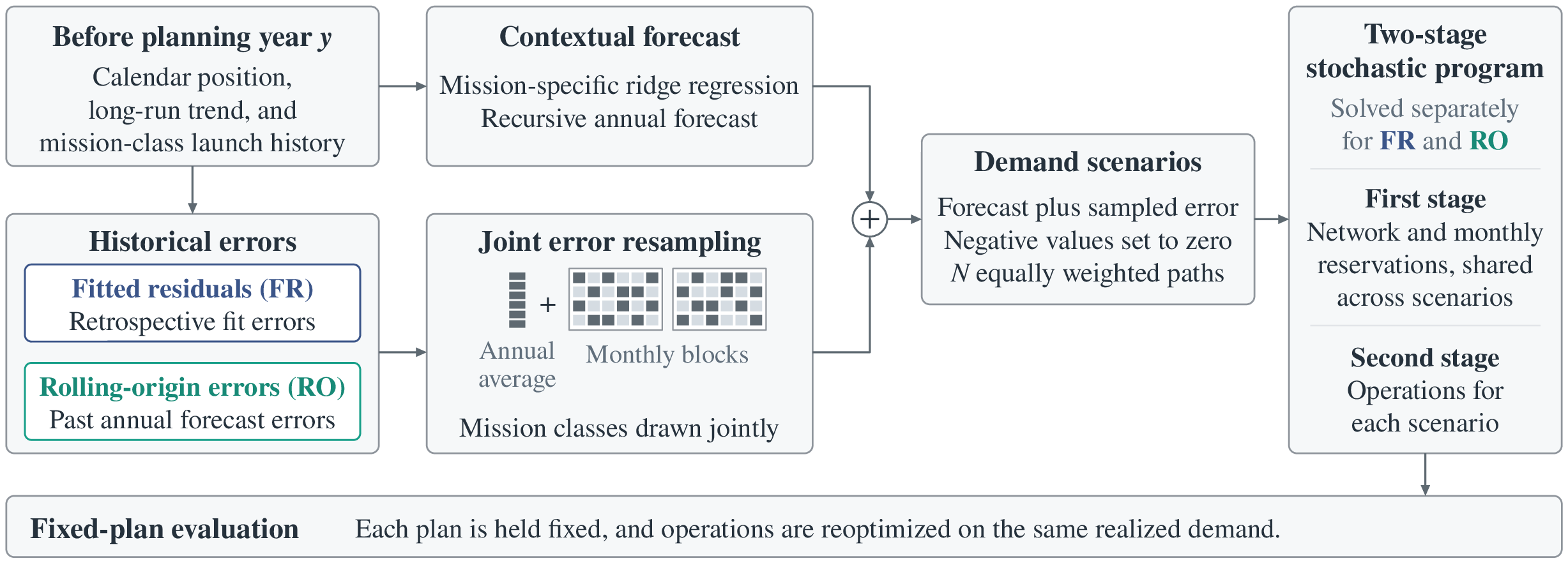}
\caption{Contextual ER-SAA for planning year $y$. FR and RO add different historical errors to a common contextual forecast, and each scenario set enters the same two-stage model. We evaluate the resulting fixed plans on the same realized annual demand.}
\label{fig:v373-contextual}
\end{figure}

Contextual stochastic optimization uses information observed before the planning decision to represent uncertain demand conditional on that information \citep{bertsimas2020predictive,sadana2025survey}. We construct the demand scenarios for the two-stage model by adding resampled historical errors, either fitted residuals or rolling-origin forecast errors, to a contextual forecast. Figure~\ref{fig:v373-contextual} summarizes the approach.

\subsection{Contextual demand scenarios}
\label{sec:contextual-scenarios}

For planning year $y$, let $\mathcal I_y$ denote the information available on the planning date, which consists of the calendar of year $y$ and the monthly launch records of each mission class through December of year $y-1$. Let $\widetilde D_y=(\widetilde D_{ykt},\ k\in\mathcal K,\ t\in\mathcal T)^{\mathrm T}$ denote the random demand of year $y$. The contextual counterpart of \eqref{eq:stochastic-expectation} is
\begin{equation}
\begin{aligned}
\min_v\quad & C_1(v)+\mathbb E\bigl[\Phi(v;\widetilde D_y)\bigm|\mathcal I_y\bigr]\\
\text{s.t.}\quad & v\in\mathcal V.
\end{aligned}
\label{eq:contextual-sp}
\end{equation}
Problem \eqref{eq:contextual-sp} has the same costs and feasible set as \eqref{eq:stochastic-expectation}, which is written in terms of $\widetilde D$. It replaces $\widetilde D$ with $\widetilde D_y$ and takes the expectation with respect to the conditional distribution of $\widetilde D_y$ given $\mathcal I_y$.

The ER-SAA approach was first proposed by \citet{kannan2025ddsaa}, and it constructs scenarios by adding empirical residuals to the current contextual forecast and, when needed, projecting the result onto the demand support. In the standard ER-SAA formulation, the residual-based scenarios enter the sample average with equal weights. We retain the forecast-plus-residual structure but resample annual error levels and monthly blocks jointly for all mission classes, as Section~\ref{sec:scenario-design} specifies. A related procurement application uses covariate forecasts and residuals to construct scenario trees \citep{ban2019residualtree}. Our annual demand scenarios take the form
\begin{equation}
 D_y^{r}=\Pi_{+}\!\left\{\widehat D_y+\varepsilon^{r}\right\},
 \qquad r=1,\ldots,N,
 \label{eq:ersaa-scenario}
\end{equation}
where $\widehat D_y$ is the forecast of the annual demand trajectory computed from $\mathcal I_y$ by the predictor \eqref{eq:predictor} below, $\Pi_+$ enforces nonnegative demand, and $\varepsilon^{r}$ is a resampled annual error path.

For mission class $k$ and month $t$ of year $y$, we compute the forecast recursively as
\begin{equation}
\begin{aligned}
\widehat D_{ykt}=\max\bigl\{0,\;&\widehat\beta^{(y)}_{0k}+\widehat\beta^{(y)}_{1k}\theta_{yt}+\widehat\beta^{(y)}_{2k}\sin(2\pi t/T)\\
&+\widehat\beta^{(y)}_{3k}\cos(2\pi t/T)+\widehat\beta^{(y)}_{4k}\widehat D_{y,k,t-1}+\widehat\beta^{(y)}_{5k}D_{y-1,k,t}\bigr\},
\end{aligned}
\label{eq:predictor}
\end{equation}
where $\theta_{yt}=12(y-2015)+(t-1)$ and $\widehat D_{y,k,0}:=D_{y-1,k,T}$. The superscript $(y)$ indicates coefficients estimated from records before year $y$. The first term $\widehat\beta^{(y)}_{0k}$ is a baseline for mission class $k$. The second term represents change over time, with $\theta_{yt}=0$ in January 2015, the first month of the launch records (Section~\ref{sec:data-network}). The sine and cosine terms represent differences across calendar months that repeat every year. The last two terms use demand in the preceding month and in the same month of the preceding year. For January, the preceding month is December of year $y-1$, whose demand is observed. For later months, demand in year $y$ is not yet observed, and the predictor uses the forecast for the preceding month instead.

\subsection{Fitted and rolling-origin errors}

We use two error constructions: ER-SAA with fitted residuals (FR-ER-SAA, or FR) and ER-SAA with rolling-origin forecast errors (RO-ER-SAA, or RO).
For a planning decision before year $y$, FR-ER-SAA reconstructs the error for historical year $y'<y$ with the model fitted on the full window available before $y$:
\begin{equation}
e^{\mathrm{FR},(y'\mid y)}_{kt}
=D_{y'kt}-\widehat D^{\mathrm{fit},(y'\mid y)}_{kt},
\qquad k\in\mathcal K,\ t\in\mathcal T.
\label{eq:fr-residual}
\end{equation}
Here $\widehat D^{\mathrm{fit},(y'\mid y)}_{kt}$ is the nonnegative fitted value from \eqref{eq:predictor} with coefficients $\widehat\beta^{(y)}_{0k},\ldots,\widehat\beta^{(y)}_{5k}$, computed with observed demand in the preceding month and in the same month of the preceding year rather than recursive predictions.

RO-ER-SAA constructs an annual forecast error for the same historical year using only observations available before year $y'$:
\begin{equation}
e^{\mathrm{RO},(y')}_{kt}
=D_{y'kt}-\widehat D_{y'kt},
\qquad k\in\mathcal K,\ t\in\mathcal T,
\label{eq:ro-residual}
\end{equation}
where $\widehat D_{y'kt}$ is the recursive forecast \eqref{eq:predictor} for year $y'$, with coefficients $\widehat\beta^{(y')}_{0k},\ldots,\widehat\beta^{(y')}_{5k}$. RO refits the predictor using only observations before $y'$, with the same form \eqref{eq:predictor} for every year. For example, for the planning year 2025, the FR error of 2022 compares the 2022 records with values fitted on records through 2024, whereas the RO error of 2022 compares them with the forecast made from records through 2021. Both policies use the same current forecast and historical years, and both use only demand records from years before $y$.

Because FR residuals use observed demand inputs, they need not capture the error propagation of recursive annual forecasts. In-sample residuals may also understate out-of-sample prediction errors when training data are limited. \citet{kannan2025ddsaa} originally proposed leave-one-out residuals for this setting, but a leave-one-out fit to the full historical archive would use records from after the omitted year. RO instead evaluates recursive forecasts constructed using only information available before each historical year \citep{tashman2000rolling}. However, these earlier forecasts rely on shorter training histories and may contain estimation noise that is less relevant to the current planning year.

\subsection{Annual scenario construction}
\label{sec:scenario-design}

A historical year can differ from the forecast both in its average error and in its monthly pattern. For planning year $y$ and a given error construction, let $\mathcal H_y$ denote the set of historical years available for resampling, and write $e_{y'kt}$ for the FR or RO error of mission class $k$ in month $t$ of year $y'\in\mathcal H_y$. The average error of year $y'$ for mission class $k$ is
\begin{equation}
\bar e_{y'k}=\frac{1}{T}\sum_{t\in\mathcal T}e_{y'kt},
\label{eq:level-shape}
\end{equation}
and $e_{y'kt}-\bar e_{y'k}$ is the deviation of month $t$ from this average. We use moving-block resampling to draw consecutive months from historical error paths, retaining their order within each sampled block.
The circular version lets a block continue from the end of a recorded sequence to its beginning \citep{politis1992circular}. We apply it within one historical year, and thus a block may continue past December into January of the same year. For example, a six-month block starting in November takes November, December, January, February, March, and April of the selected year.

\paragraph{Scenario-generation steps.}
Given the current forecast $\widehat D_y$, the set $\mathcal H_y$, and a block length $L$ dividing $T$, let $B=T/L$ be the number of blocks per annual path. We construct each scenario as follows.
\begin{enumerate}[leftmargin=1.6em,itemsep=0.3em,topsep=0.3em]
\item \textit{Sample annual and monthly errors.} Draw one year $y_0^r$ from $\mathcal H_y$ for the average errors $\bar e_{y_0^r,k}$ of all mission classes. Independently draw $B$ years from $\mathcal H_y$ and $B$ starting months from $\mathcal T$ for the monthly blocks. All draws are uniform with replacement.
\item \textit{Assemble a monthly path.} From each year selected for a block, take $L$ consecutive monthly deviations $e_{y'kt}-\bar e_{y'k}$, continuing from month $T$ to month $1$ when needed. Concatenate the $B$ blocks into the annual path $\delta^r=(\delta^r_{kt},\ k\in\mathcal K,\ t\in\mathcal T)^{\mathrm T}$. We use the same selected years and starting months for all mission classes.
\item \textit{Restore the sampled average error.} Recenter the concatenated path separately for each mission class and add the average error of year $y_0^r$:
\begin{equation}
\varepsilon^{r}_{kt}
=\bar e_{y_0^r,k}+\delta^r_{kt}
-\frac{1}{T}\sum_{t'\in\mathcal T}\delta^r_{kt'},\qquad k\in\mathcal K,\ t\in\mathcal T.
\label{eq:recenter}
\end{equation}
We then add $\widehat D_y$ and project negative demand to zero as in \eqref{eq:ersaa-scenario}.
\end{enumerate}

\begin{figure}[htbp!]
\centering
\includegraphics[width=0.8\textwidth]{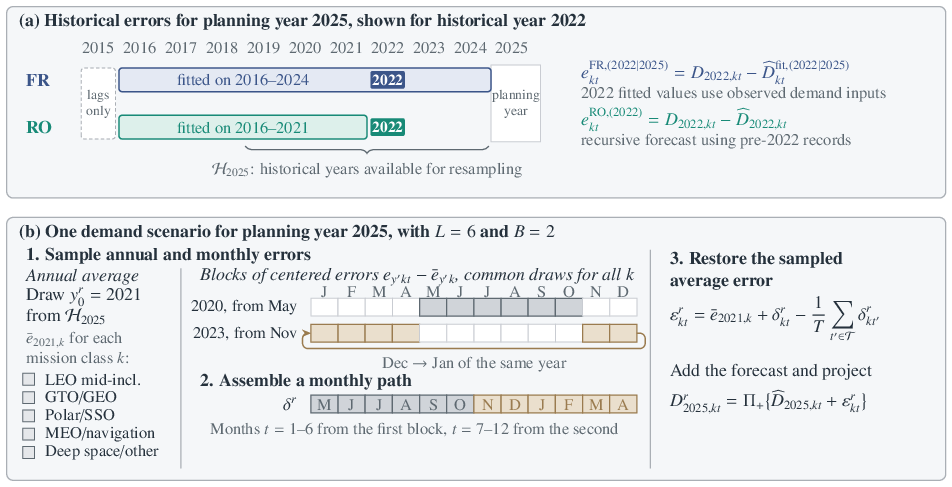}
\caption{Construction of the demand scenarios for planning year 2025. Panel (a) shows the records behind the FR and RO errors of historical year 2022. Panel (b) builds one scenario from one historical year's average error for each mission class and two six-month blocks of centered monthly errors. Each square on the left represents the average error of one mission class in the sampled year. The month strips show the common block draws across mission classes. Letters in $\delta^r$ give the source months of each block.}
\label{fig:scenario-construction}
\end{figure}

Figure~\ref{fig:scenario-construction} illustrates these steps, and Section~\ref{sec:ersaa-properties} characterizes what they preserve. Note that traditional SAA applies the same construction to observed demand without adding a current forecast.
The construction combines observed annual error levels with several within-year patterns instead of fitting a high-dimensional error distribution to a short historical archive. Because we sample each monthly block jointly across mission classes, each block retains the observed cross-class dependence and month order. We draw the average errors and the monthly blocks independently and assume that monthly deviations can shift across calendar positions through circular starts. As a result, the construction does not retain dependence across block joins or the original pairing of average errors with monthly patterns. Section~\ref{sec:base-load-results} compares these plans with whole-year controls, which use each historical year's complete error path as one scenario without block resampling or re-centering.
Section~\ref{sec:sample-size} assesses the scenario count with repeated samples and independent simulation \citep{kleywegt2002saa,bayraksan2006quality}, and Section~\ref{sec:design} evaluates the resulting plans on common realized demand.

\subsection{Properties of the ER-SAA scenarios}
\label{sec:ersaa-properties}

We further investigate which features of the historical errors the planning sample inherits, and which it discards. Let $m_y=|\mathcal H_y|$, let $\mathbb Q_y$ denote the distribution of the draws in the scenario-generation steps, and let $\bar e_{\mathcal H_y,k}=m_y^{-1}\sum_{y'\in\mathcal H_y}\bar e_{y'k}$ denote the mean average error of mission class $k$ over the historical years. We write $\check D^r_{ykt}=\widehat D_{ykt}+\varepsilon^r_{kt}$ for a scenario before projection, so that $D^r_{ykt}=\max\{0,\check D^r_{ykt}\}$ by \eqref{eq:ersaa-scenario}.
\begin{lemma}[Error levels and means]
\label{lem:ersaa-moments}
For every scenario $r$ and mission class $k\in\mathcal K$, (a) $\sum_{t\in\mathcal T}\varepsilon^r_{kt}=T\,\bar e_{y_0^r,k}=\sum_{t\in\mathcal T}e_{y_0^r,kt}$, and (b) $\mathbb E_{\mathbb Q_y}[\varepsilon^r_{kt}]=\bar e_{\mathcal H_y,k}$ for every month $t\in\mathcal T$.
\end{lemma}
For construction $P\in\{\mathrm{FR},\mathrm{RO}\}$, we add the superscript $P$ to $\bar e_{y'k}$, $\bar e_{\mathcal H_y,k}$, and $\check D^r_{ykt}$. Matched draws mean that FR and RO use the same set $\mathcal H_y$, the same year $y_0^r$, and the same block years and starting months for each $r$, as in our experiments.
\begin{proposition}[Annual totals of ER-SAA scenarios]
\label{prop:annual-totals}
For every planning year $y$, the following statements hold.
\begin{enumerate}[label=(\alph*),leftmargin=2em,itemsep=0.1em,topsep=0.2em]
\item For every $r$, the vector of annual totals before projection equals $\bigl(\sum_{t}\widehat D_{ykt}+\sum_{t}e_{y_0^r,kt}\bigr)_{k\in\mathcal K}$. Under $\mathbb Q_y$, it takes the value $\bigl(\sum_{t}\widehat D_{ykt}+\sum_{t}e_{y'kt}\bigr)_{k\in\mathcal K}$ with probability $1/m_y$ for each $y'\in\mathcal H_y$, regardless of the block length and the block draws.
\item For every $r$, $k$, and $t$, $D^r_{ykt}=\check D^r_{ykt}+\max\{0,-\check D^r_{ykt}\}\ge\check D^r_{ykt}$, and $\mathbb E_{\mathbb Q_y}[D^r_{ykt}]\ge\widehat D_{ykt}+\bar e_{\mathcal H_y,k}$.
\item Under matched draws, $\sum_{t}\check D^{\mathrm{RO},r}_{ykt}-\sum_{t}\check D^{\mathrm{FR},r}_{ykt}=T\bigl(\bar e^{\mathrm{RO}}_{y_0^r,k}-\bar e^{\mathrm{FR}}_{y_0^r,k}\bigr)$ for every $r$ and $k$, with expectation $T\bigl(\bar e^{\mathrm{RO}}_{\mathcal H_y,k}-\bar e^{\mathrm{FR}}_{\mathcal H_y,k}\bigr)$ under $\mathbb Q_y$.
\end{enumerate}
\end{proposition}
We refer to the Appendix~\ref{app:proofs} for detailed proofs of Lemma \ref{lem:ersaa-moments} and Proposition \ref{prop:annual-totals}. These results separate the roles of the two resampling layers. The year-level draw alone sets the annual total of each mission class before projection and reproduces the archived annual errors exactly, whereas the monthly blocks redistribute each total across months without changing it. Drawing more scenarios therefore cannot widen the range of annual totals beyond what the archive supports. Part~(c) shows that FR and RO differ in their annual totals only through the gap between their average errors in the sampled year, and RO's positive errors in past growth years therefore raise its totals above FR's (Section~\ref{sec:base-load-results}). Part~(b) adds that projection can only raise the scenario means. Lemma~\ref{lem:ersaa-moments}(b) also reveals a limitation of circular starts, which spread any month-specific mean error evenly across the year and leave the seasonal pattern of the expected scenarios to the forecast alone.

\section{Numerical Experiments}
\label{sec:design}

We compare the plans produced by alternative demand representations and examine how the selected networks respond to demand growth, planning--realization mismatch, and capacity and cost parameters.

\subsection{Data and implementation}
\label{sec:data-network}

We aggregate U.S. launch records from 2015 through 2025 into monthly workload for five mission classes, with $T=12$ months in each planning year. Each retained record, including a failed or partially failed attempt, contributes one launch-equivalent unit. The resulting series measures launch activity rather than payload mass, successful deliveries, or all requested missions. Unassigned demand and backlog in the experiments are therefore outcomes of the reference model rather than estimates of historically rejected or delayed missions. Appendix~\ref{app:parameter-justification} gives the data-selection and aggregation rules.
For each planning year $y$, we estimate the coefficients in \eqref{eq:predictor} separately for each mission class by ridge regression \citep{hoerl1970ridge} on the monthly demand recorded before $y$. Estimation starts in January 2016, and the 2015 records supply only lagged demand inputs. Launch locations, supplier attributes, and mission--site compatibility enter the network model rather than this predictor.

The reference network contains 45 supplier regions and eight launch sites, with four established sites and four candidates. All 360 supplier--launch pairs are available for activation. Great-circle distance determines transportation costs and a one- or two-month lead time, while mission--site compatibility rules restrict demand assignments. The launch records come from Launch Library 2, and NASA supplier-location evidence and U.S. Census geography define the supplier regions. Appendices~\ref{app:parameter-justification} and~\ref{app:compatibility} document the construction and exact parameters.

All policies share the same normalized economic coefficients. Completion provides mission-dependent planning value, whereas capacity commitment, infrastructure activation, operations, backlog, and unassigned demand incur costs. We set relative cost differences across sites qualitatively, based on geography and operating conditions. Established-site capacities use the maximum monthly activity in the full 2015--2025 panel, multiplied by $1.25$, rounded up, and bounded below by three. Candidate capacities are reference planning assumptions. These capacities define a fixed retrospective reference network rather than a reconstruction of the capacity available at each historical planning date. Section~\ref{sec:sensitivity} compares it with a network calibrated on 2015--2021 records. We calibrate supplier capacity using data through 2021. Appendix~\ref{app:parameter-justification} reports the resulting cost values, the capacity rule, and the capacities.
Chronological validation on 2019--2021 selects the mission-specific ridge family, which performs best among the prespecified regression families and is competitive with seasonal benchmarks. For each current or historical forecast, we select the ridge penalty from $\{0.01,0.1,1,10,100\}$ using its pre-year training window (see Appendix~\ref{app:predictor-selection}).

For each planning year, we construct the forecast and historical errors in Section~\ref{sec:contextual} using only pre-year observations. For resampling, we use up to six of the most recent years preceding the planning year, starting with 2018. This rule gives four, five, six, and six such years for 2022--2025, respectively. We use $L=6$ months and $B=2$ circular blocks per annual path. Among the candidate lengths that permit multiple blocks per year, six months minimizes the pre-2022 dependence score (see Appendix~\ref{app:scenario-diagnostics}). The score compares the correlations of errors one, three, and six months apart and across mission classes in generated and archived errors.
The main experiments use $N=100$ equally weighted annual paths, with matched random draws for FR and RO\@. Appendix~\ref{app:scenario-diagnostics} reports how the nonnegativity projection affects annual means, variation, and correlations.

The matched experiment covers planning years $y\in\{2022,2023,2024,2025\}$ and demand multipliers $\eta\in\{1,\ldots,10\}$. The contextual point policy solves \eqref{eq:deterministic} with the current forecast as its demand input. Traditional SAA, FR-ER-SAA, and RO-ER-SAA solve \eqref{eq:master} with their respective scenario samples. The perfect-information benchmark minimizes the same economic objective after observing the realized annual path. We call $\eta=1$ the base-load setting, in which planning inputs and realized demand are unscaled. The multiplier scales both planning scenarios and realized demand, while forecast fitting, costs, capacities, and compatibility remain fixed. Unless stated otherwise, objective values in this section are realized net costs, comprising the first-stage cost and optimized recourse cost on the realized path.

We run all the experiments and solve Model~\eqref{eq:master} using  Gurobi 12.0.2 on an Apple M4 computer (10 CPU cores, 24~GB unified memory), using four threads per solve, at most two concurrent solves, and no warm starts. All 200 main planning cases, covering four planning years, ten demand multipliers, four planning policies, and the perfect-information benchmark, meet this threshold, and 162 of them reach the $0.2\%$ target. Across all 383 planning cases, only nine sensitivity solves end above $1\%$, and Appendix~\ref{app:additional-robustness} identifies them.

\subsection{Demand scenarios and plan performance}
\label{sec:base-load-results}

We first ask which demand representation leads to better commitments when the network must be planned a year ahead. Table~\ref{tab:v371-base} compares the base-load plans on realized demand. Averaged over the four years, both ER-SAA policies reserve more capacity, complete more demand, and obtain lower net cost than the contextual point and traditional SAA policies. RO performs best on both measures and comes within $7.8\%$ of the perfect-information net cost. Every policy optimizes its recourse after observing the full annual path, and this common advantage leaves the comparison of advance commitments intact. The table also reports RO-mean, a deterministic control that we introduce below.

\begin{table}[htbp!]
\centering
\caption{Base-load performance on realized demand, averaged over 2022--2025. Objective values are normalized net costs, and completed demand and reservations are in launch-equivalent units. The perfect-information (PI) benchmark optimizes with realized demand known, whereas RO-mean uses the mission--month means of the RO scenarios. Gap to PI is $(J-J_{\mathrm{PI}})/|J_{\mathrm{PI}}|\times100\%$, where $J$ and $J_{\mathrm{PI}}$ are the four-year mean objective values of the policy and of PI\@. Bold entries mark the best value among the four main planning policies and, for reserved capacity, the largest value.}
\label{tab:v371-base}
\begin{tabular}{lrrrr}
\toprule
Policy & Objective value & Completed demand & Reserved capacity & \shortstack{Net-cost gap\\to PI (\%)} \\
\midrule
Contextual point & $-489.74$ & $89.03$ & $89.03$ & $36.3$ \\
Traditional SAA & $-516.14$ & $92.21$ & $92.21$ & $32.9$ \\
FR-ER-SAA & $-590.53$ & $101.79$ & $101.79$ & $23.2$ \\
RO-ER-SAA & $\mathbf{-709.21}$ & $\mathbf{117.99}$ & $\mathbf{125.06}$ & $\mathbf{7.8}$ \\
Perfect information & $-769.11$ & $124.75$ & $124.75$ & $0.0$ \\
\addlinespace
RO-mean control & $-596.42$ & $102.90$ & $103.77$ & $22.5$ \\
\bottomrule
\end{tabular}
\end{table}

\begin{figure}[htbp!]
\centering
\includegraphics[width=\linewidth]{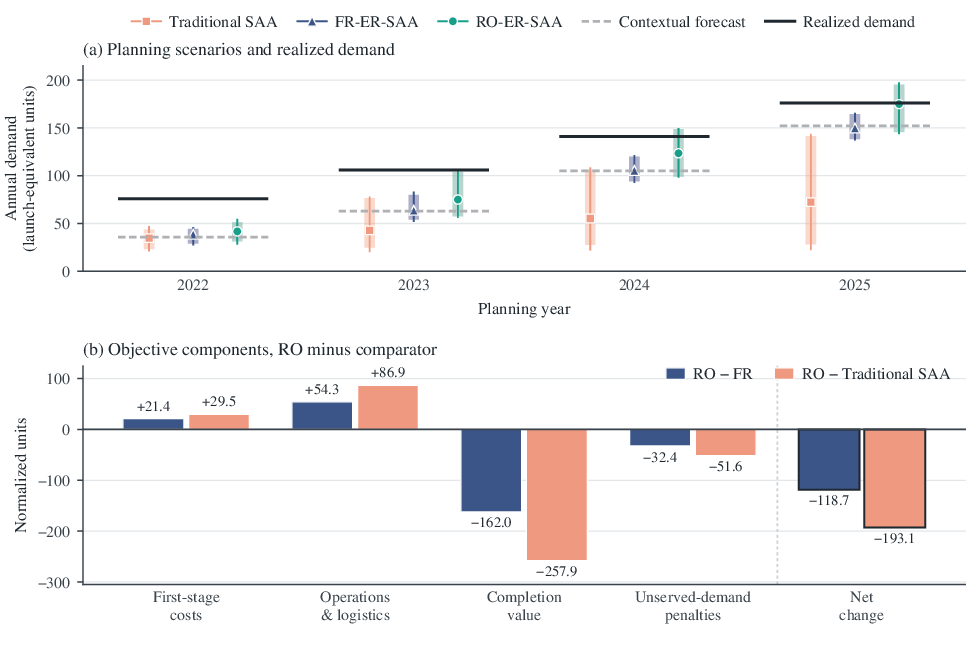}
\caption{Demand-scenario distributions and the cost of base-load plans. Panel (a) reports annual totals of the 100-scenario samples. Markers are means, shaded bars span the 10th--90th percentiles, and thin lines span the minimum and maximum. Gray dashed and black lines mark the common contextual forecast and realized demand. Panel (b) decomposes the four-year mean objective difference, RO minus comparator. Negative values favor RO.}
\label{fig:v377-mechanism}
\end{figure}

Why does RO commit more? Figure~\ref{fig:v377-mechanism}(a) traces the answer to the demand inputs. FR and RO use the same current forecast, but their historical errors differ in estimation windows and in the inputs used for historical predictions. Their scenario means are approximately 0.98--1.08 and 1.15--1.19 times the forecast, respectively. By Proposition~\ref{prop:annual-totals}(c), this gap in annual levels comes entirely from the difference between the RO and FR average errors of the sampled historical years, up to the effect of projection. FR errors, computed from retrospective fits with observed demand inputs, have relatively small means in these evaluations. In contrast, RO errors retain the positive forecast errors of recent growth years, in which earlier recursive annual forecasts underpredicted demand, and these errors raise the RO scenario means. Nonnegativity projection contributes little to the later-year difference, although its effect is larger in 2022 (Table~\ref{tab:v375-clipping}). In 2022 and 2023, realized annual demand exceeds the maxima of the 100 RO planning-scenario totals ($76$ versus $54.93$ and $106$ versus $105.99$, respectively). Proposition~\ref{prop:annual-totals}(a) explains this ceiling. Before projection, the annual totals take at most $m_y$ distinct values, one for each historical year, and the sample cannot exceed the largest archived annual error however many scenarios we draw. The realized annual total exceeds the FR sample maximum in every evaluation year, whereas it falls within the range of RO annual totals in 2024 and 2025.

Figure~\ref{fig:v377-mechanism}(b) shows what the extra commitment buys by decomposing the economic differences into first-stage costs, operations and logistics costs, completion value, and unserved-demand penalties. Relative to FR, RO's additional completion value and lower unserved-demand penalties exceed its added first-stage and operating expenditure by $118.68$.

Next, we examine whether the RO's advantage is only a matter of planning for more demand. We use two controls to separate the level of the planning demand from its variation. RO-mean replaces the 100 RO scenarios by their element-wise mean, $\bar D^{\mathrm{RO}}_{ykt}=N^{-1}\sum_{r=1}^N D^{\mathrm{RO},r}_{ykt}$, and solves \eqref{eq:deterministic} for that trajectory. It has the same mean demand as RO for every mission class and month. FR-scaled retains all 100 FR scenarios and multiplies each by the ratio of the RO to FR sample mean annual total. Its annual mean matches RO, but its mission--month means need not. Neither control uses realized demand to set its planning input. We also evaluate the RO-mean and RO plans on the same 100 RO planning scenarios, fixing every first-stage decision and reoptimizing the second-stage operating decisions. We refer to Appendices~\ref{app:ro-mean-control} and~\ref{app:mean-scaled-control} for complete results of comparisons.

Relative to RO-mean, RO reserves $21.29$ more units and completes $15.10$ more units per year on average. The gains of $151.51$ in completion value and $30.30$ in reduced unserved-demand penalties outweigh its additional first-stage and operating costs of $18.41$ and $50.60$, lowering the objective by $112.80$. RO also has a lower mean objective when we evaluate both fixed plans on the same RO planning sample (Table~\ref{tab:ro-mean-finite}). Thus, replacing the point forecast with the scenario means improves the deterministic plan, and retaining the full scenarios yields further gains in these four years. Proposition~\ref{prop:convexity} explains the direction of this gap, because a model built for mean demand never overstates the expected operating net cost of a network and therefore undervalues the reservations that protect against high-demand scenarios.

FR-scaled recovers $79.2\%$ of the aggregate FR--RO objective difference and $78.6\%$ of the completed-demand difference (Table~\ref{tab:mean-scaled-control}). This adjustment changes both the mean and the absolute dispersion of the FR sample, whereas RO-mean keeps RO's mission--month means and removes scenario variation.

The benefit of additional commitments depends on realized demand. In 2023, RO completes $10.44$ more units than FR-scaled, all in the LEO mid-inclination class, and has an objective value $78.56$ lower. In 2025, both complete all $176$ units, whereas RO-mean leaves $4.60$ units incomplete, and FR-scaled reserves $6.03$ fewer units than RO and has an objective value $6.51$ lower.

\begin{figure}[htbp!]
\centering
\includegraphics[width=\linewidth]{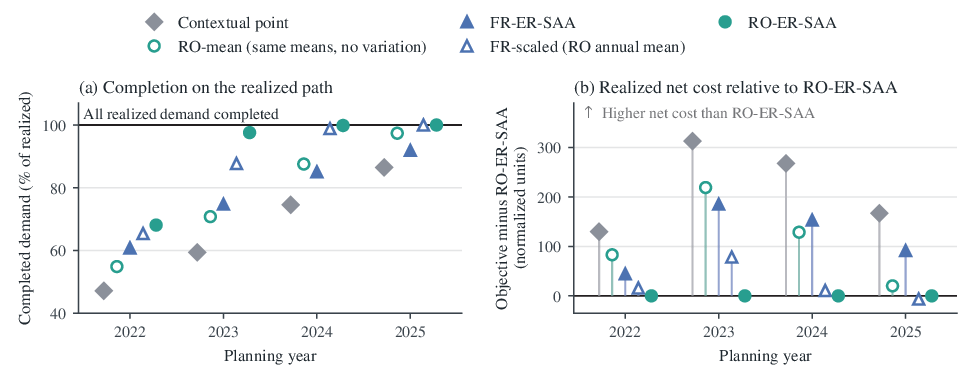}
\caption{Base-load plans and the two demand-distribution controls by planning year. Panel (a) reports completed demand as a percentage of realized annual demand. Panel (b) reports each plan's realized objective minus that of RO-ER-SAA\@. Detailed values are in Tables~\ref{tab:ro-mean-realized} and~\ref{tab:mean-scaled-control}.}
\label{fig:base-load-controls}
\end{figure}

Figure~\ref{fig:base-load-controls} shows these comparisons year by year. RO-mean completes less demand and incurs a higher net cost than RO in all four years. Raising the scenario mean accounts for most of the FR--RO difference, but planning against the full scenario set adds value that a plan for the mean cannot capture.

A base-load control that treats complete historical years as equally weighted scenarios, following the basic ER-SAA construction, preserves calendar positions and the pairing of annual error levels with monthly patterns. It yields the same ordering in every evaluation year, with RO first, FR second, and traditional SAA third, and it lowers four-year mean completion by at most $1.08$ units relative to block resampling (Appendix~\ref{app:whole-year-controls}). Thus, the policy ordering in these base-load evaluations does not depend on block recombination.

For planners, these comparisons carry a simple message. A point forecast, even a contextual one, understates how much capacity a growing system needs. Scenarios built from out-of-sample forecast errors carry forward the tendency of past forecasts to underpredict growth, and planning against the full scenario set adds value beyond planning against its mean.

\subsection{Network response to demand stress}

We next ask how the network should grow as demand rises. The stress grid consists of the 200 main planning cases described in Section~\ref{sec:data-network}, and each multiplier defines a separate annual planning problem. The reference-network completion ceiling is $473.95$ units. A continuous readiness-flow relaxation with all sites, suppliers, and lanes available yields this upper bound, and one evaluated high-load plan attains it under the mission and demand constraints (Appendix~\ref{app:completion-bound}).

\begin{figure}[htbp!]
\centering
\includegraphics[width=\linewidth]{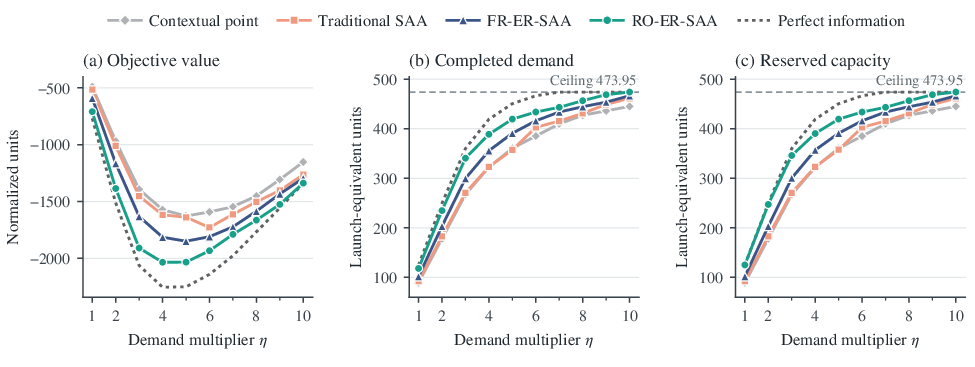}
\caption{Policy performance under matched demand stress. Panels report the mean across the four planning years: (a) objective value, (b) completed launch demand, and (c) reserved launch capacity. Horizontal dashed lines mark the reference-network completion ceiling.}
\label{fig:v371-regimes}
\end{figure}

Figure~\ref{fig:v371-regimes} scales planning and realized demand together. None of the four planning policies activates a candidate site at base load. As demand rises, reservations first increase within the established sites. Candidate sites then enter, and completions approach the reference-network ceiling. At high loads, rising total unserved-demand penalties and other costs outweigh the value of further completions. Objective values therefore worsen even as completed demand increases. Reservations do not grow in proportion to demand, and different reservations or networks can deliver the same completed workload. At every tested demand multiplier, RO has the lowest mean objective and greatest mean completed demand among the four main planning policies.

Table~\ref{tab:v371-transitions} reports the first tested multiplier at which each policy opens a candidate site or reaches the completion ceiling. For example, RO first opens a candidate at $\eta=7,4,3,$ and $2$ in successive planning years. The smaller multipliers in later years reflect larger demand baselines under the same opening costs. In 2023, RO reaches the completion ceiling at $\eta=6$, compared with $7$ for FR, $8$ for the contextual point policy, and $10$ for traditional SAA\@.

\begin{table}[htbp!]
\centering
\caption{First tested demand multiplier with any candidate site active, or completed demand within 0.05 units of the reference-network ceiling. A dash means the threshold is not reached by $\eta=10$.}
\label{tab:v371-transitions}
\small
\begin{minipage}[t]{0.48\linewidth}
\centering
\textbf{(a) Candidate entry}\par\smallskip
\begin{tabular}{lrrrr}
\toprule
Year & Point & Traditional & FR & RO \\
\midrule
$2022$ & $10$ & $8$ & $8$ & $7$ \\
$2023$ & $6$ & $6$ & $5$ & $4$ \\
$2024$ & $4$ & $4$ & $3$ & $3$ \\
$2025$ & $3$ & $3$ & $3$ & $2$ \\
\bottomrule
\end{tabular}
\end{minipage}
\hfill
\begin{minipage}[t]{0.48\linewidth}
\centering
\textbf{(b) Completion ceiling}\par\smallskip
\begin{tabular}{lrrrr}
\toprule
Year & Point & Traditional & FR & RO \\
\midrule
$2022$ & -- & -- & -- & $10$ \\
$2023$ & $8$ & $10$ & $7$ & $6$ \\
$2024$ & $5$ & $7$ & $5$ & $4$ \\
$2025$ & $4$ & $5$ & $3$ & $3$ \\
\bottomrule
\end{tabular}
\end{minipage}
\par\smallskip
\begin{minipage}{.96\linewidth}\footnotesize
\textit{Notes.} Point is the contextual point-forecast policy, and Traditional is traditional SAA\@. FR and RO are the two ER-SAA policies. Thresholds are grid values, not interpolated breakpoints.
\end{minipage}
\end{table}

We test set inclusion across adjacent multipliers in the eight FR/RO year--policy paths. A transition is nested when every element active at $\eta$ remains active at $\eta+1$. Launch-site sets are nested in all 72 transitions. Supplier sets are nested in 70 of 72 transitions and remain nested throughout six of the eight year--policy sequences. Active and positive-flow lane sets are nested in 35 and 37 transitions, respectively, but never throughout a complete path. Thus, launch-site entry is cumulative, supplier entry is nearly so, and lanes are frequently replaced.

\begin{figure}[htbp!]
\centering
\includegraphics[width=.92\linewidth]{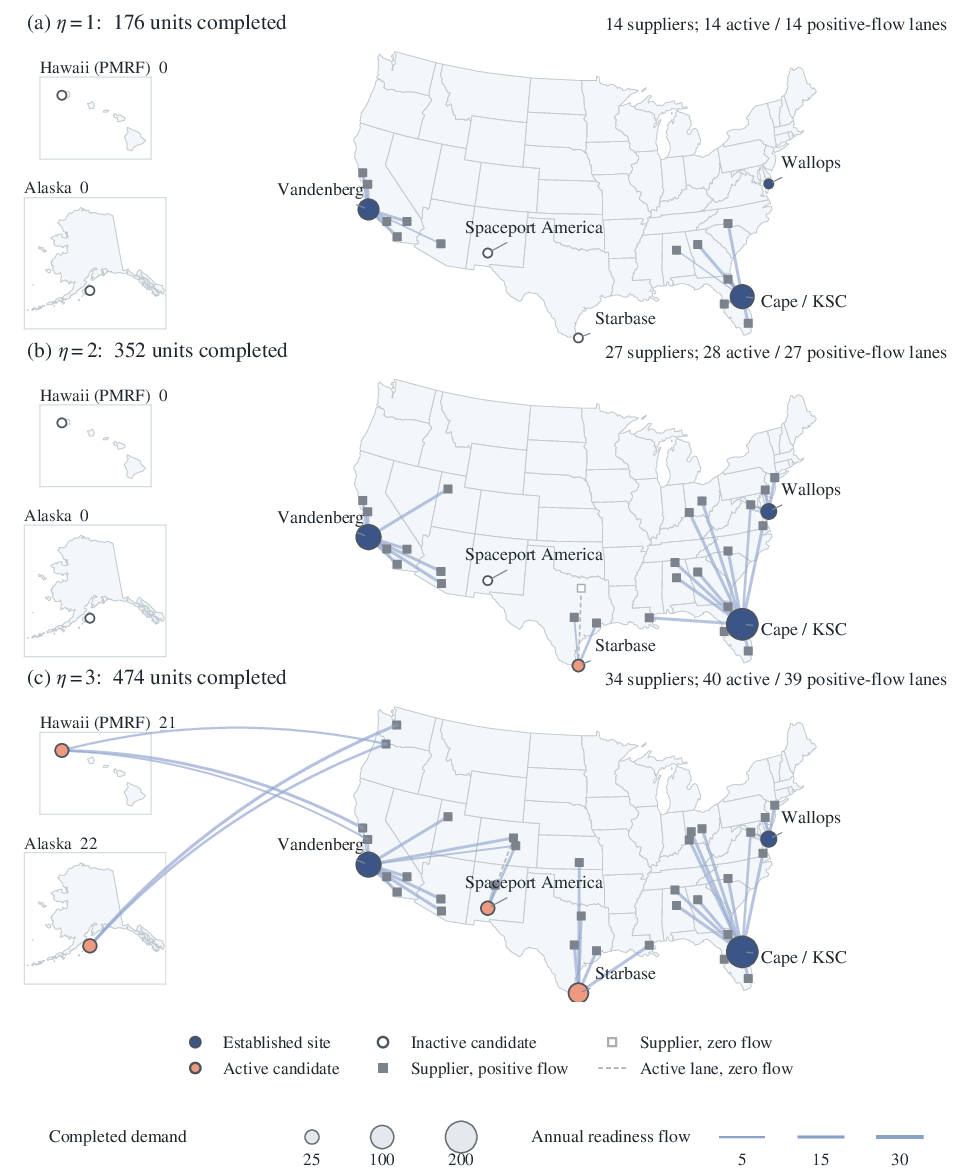}
\caption{2025 RO-ER-SAA networks at $\eta=1,2,3$. Launch-site marker size indicates completed demand, and solid blue line width indicates annual readiness flow. Squares denote activated suppliers. Hollow squares and dashed lines identify zero realized flow. We combine Cape and KSC only for display, with completions and flows summed. Launch-site counts in the text treat them as separate sites. Hawaii (PMRF) denotes the Pacific Missile Range Facility on Kauai.}
\label{fig:v372-eta-map}
\end{figure}

Figure~\ref{fig:v372-eta-map} shows the 2025 RO networks at $\eta=1,2,3$. Launch-site counts rise from four to five to eight and supplier counts from 14 to 27 to 34. Starbase enters first, followed by the other candidates. The plans retain all active sites and suppliers, whereas positive-flow lanes change at both transitions. The lesson for planners is that the two layers of the network deserve different commitments. Launch sites behave like long-lived infrastructure that, once opened, stays useful as demand grows. Lane arrangements behave like contracts that should be revisited as site capacity commitments increase, even when the sets of launch sites and suppliers stay the same.

\subsection{Planning--realization mismatch}
\label{sec:mismatch-results}

In this section, we hold each plan fixed and evaluate it when demand differs from the anticipated load. The mismatch experiment separates the planning multiplier $\etaP$ from the realized multiplier $\etaR$. We fix each of the 120 first-stage plans from the three stochastic policies and evaluate it at all ten realized multipliers, giving 1,200 recourse evaluations. For a fixed $\etaR$, we compare $\etaP=\etaR-d$ with $\etaP=\etaR+d$ whenever both planning multipliers lie in $\{1,\ldots,10\}$. Because the unscaled scenario distribution can already differ from the realized path, equal multiplier distances can correspond to different forecast errors. The grid contains 240 such comparisons. Realized demand relative to the $473.95$-unit reference ceiling defines below ($<0.85$), near ($0.85$--$1.15$), and beyond ($>1.15$) subgroups.

For policy $P$, let $J_P(\etaP,\etaR)$ and $Q_P(\etaP,\etaR)$ denote its realized net cost and completed demand when the planning multiplier is $\etaP$ and the realized multiplier is $\etaR$. Relative to the same policy planned at the matching load, we define
\[
\begin{aligned}
\Delta J_P(\etaP,\etaR)
&=J_P(\etaP,\etaR)-J_P(\etaR,\etaR),\\
\Delta Q_P(\etaP,\etaR)
&=Q_P(\etaR,\etaR)-Q_P(\etaP,\etaR).
\end{aligned}
\]
Positive values indicate economic deterioration and completion loss. Because the reference is the matched plan rather than the perfect-information optimum, a plan formed for a different load can have a lower realized objective. We call $\etaP<\etaR$ under-planning and $\etaP>\etaR$ over-planning. Comparing $\etaP=\etaR-d$ and $\etaP=\etaR+d$ gives the asymmetry measures
\[
\begin{aligned}
A^J_P(\etaR,d)
&=\Delta J_P(\etaR-d,\etaR)-\Delta J_P(\etaR+d,\etaR),\\
A^C_P(\etaR,d)
&=\Delta Q_P(\etaR-d,\etaR)-\Delta Q_P(\etaR+d,\etaR).
\end{aligned}
\]
Positive asymmetry means that under-planning is more damaging.

\begin{figure}[htbp!]
\centering
\includegraphics[width=\linewidth]{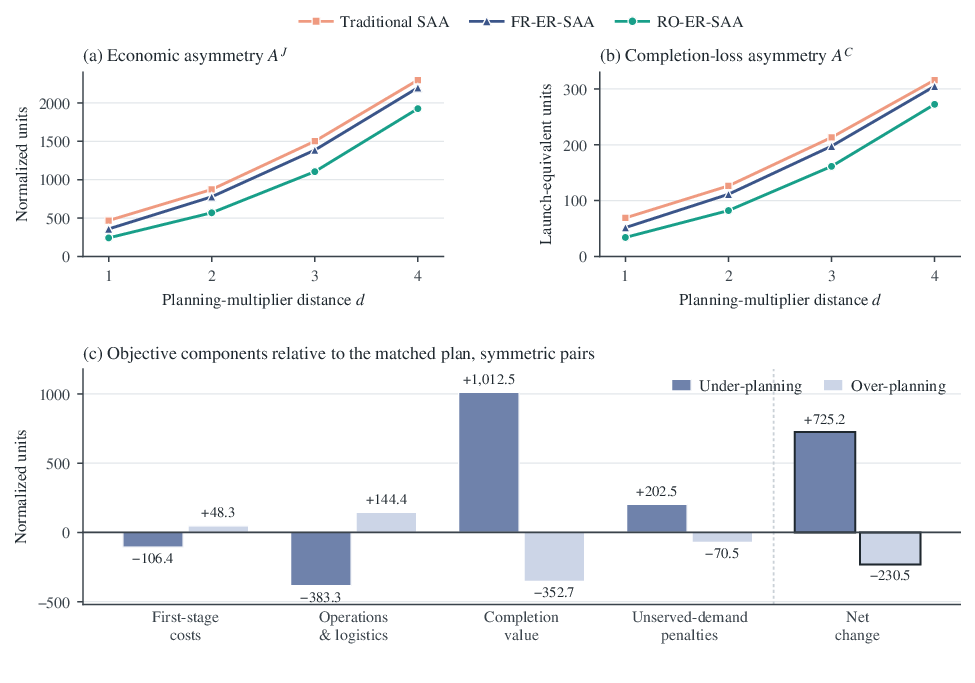}
\caption{Asymmetry under planning--realization mismatch. Panels (a) and (b) show mean economic and completion-loss asymmetry at common realized multipliers $\etaR\in\{5,6\}$, by planning-multiplier distance $d$. Each policy--distance mean uses the same eight year--multiplier combinations. Panel (c) reports mean objective components of the mismatched plan minus those of the same policy's matched plan over all 240 symmetric pairs, and positive values increase net cost.}
\label{fig:mismatch-directional-objective}
\end{figure}

Figure~\ref{fig:mismatch-directional-objective}(a,b) compares multiplier distances using the same realized loads, $\etaR\in\{5,6\}$. As $d$ increases from one to four, objective asymmetry averaged over the three policies rises from $355.87$ to $2{,}140.53$, and completion-loss asymmetry rises from $51.56$ to $297.82$. Both measures increase at every distance for each policy. Panel (c) reports the cost decomposition across all 240 symmetric pairs. Under-planning saves $106.44$ in first-stage costs and $383.34$ in operations and logistics, but it loses $1{,}012.47$ in completion value and adds $202.47$ in unserved-demand penalties, for a mean deterioration of $725.16$. Over-planning, by contrast, incurs more commitment and operating costs but obtains completion-value and unserved-demand benefits that yield a mean objective improvement of $230.54$ relative to the matched plan.

Across all 240 symmetric pairs in Table~\ref{tab:mismatch-expanded-summary}, under-planning has the larger objective deterioration in 210 pairs ($87.5\%$) and the larger completion loss in 187 ($77.9\%$). All three stochastic policies exhibit this tendency, and RO has the smallest average asymmetry in the tested pairs.

\begin{table}[htbp!]
\centering
\caption{Directional asymmetry over symmetric planning-multiplier pairs. The percentages are shares of pairs, not percentage changes in cost or completions. The mean values are in normalized objective units and launch-equivalent units, respectively.}
\label{tab:mismatch-expanded-summary}
\small
\begin{tabular}{lrrrrr}
\toprule
Policy & Pairs & \multicolumn{2}{c}{\shortstack{Under-planning worse\\(\% of pairs)}} & Mean $A^J$ & Mean $A^C$ \\
\cmidrule(lr){3-4}
& & Net cost & Completion & & \\
\midrule
Traditional SAA & $80$ & $95.0\%$ & $90.0\%$ & $1{,}073.05$ & $150.43$ \\
FR-ER-SAA       & $80$ & $83.8\%$ & $75.0\%$ & $986.24$ & $139.06$ \\
RO-ER-SAA       & $80$ & $83.8\%$ & $68.8\%$ & $807.80$ & $116.66$ \\
\midrule
Pooled         & $240$ & $87.5\%$ & $77.9\%$ & $955.70$ & $135.38$ \\
\bottomrule
\end{tabular}
\end{table}

The direction of the loss is most consistent when extra capacity can still raise completions. Below and near the reference ceiling, under-planning is worse on both measures in every symmetric pair. Beyond the ceiling, the shares fall to $78.7\%$ for the objective and $62.4\%$ for completions (Table~\ref{tab:v375-frontier-regime}). Because some plans already reach the maximum attainable output, further advance commitment yields a smaller benefit. This capacity-limited effect complements the 2025 base-load control, where the realized demand itself is fully completed and additional reservations also cease to help.

Leaning high is not free, however. Higher completed demand does not always yield a lower realized net cost. Across the 360 year--planning--realization combinations with $\etaP\neq\etaR$, RO never completes less demand than FR or traditional SAA, but its objective is higher than FR in 48 cases and higher than traditional SAA in 63 cases, all with $\etaP>\etaR$ (Table~\ref{tab:v375-mismatch-absolute}). Extra commitments protect completions, but they become costly when realized demand does not use them or when other resources limit throughput. The practical rule is to lean toward additional reservations while the network can still convert them into completions, and to stop leaning once the network approaches its throughput ceiling.

    \subsection{Parameter sensitivity}
\label{sec:sensitivity}

We finally ask which parameters could overturn these conclusions through sensitivity analysis. We vary supplier throughput, capacity-commitment costs, unserved-demand penalties, and established-site capacities while retaining the corresponding demand scenarios. We interpret the supplier-capacity results under the endpoint-based lane rule $\bar U_{j\ell}=\min\{\bar H_j,\bar S_\ell\}$ in Table~\ref{tab:v375-common-parameters}, and thus changing supplier capacity also changes the derived lane bounds. Launch-site capacities, costs, and other inputs remain fixed in that comparison. 

Table~\ref{tab:v371-supplier-full} reports all tested loads. Upstream delivery capacity mainly changes the shape of the supplier network. In the 2025 RO case at $\eta=5$, doubling per-supplier capacity from $1.25$ to $2.50$ reduces the supplier count from 34 to 19 and active lanes from 39 to 22. Completed demand increases by only $0.75$ units, and all four candidate launch sites remain open. 

\begin{table}[htbp!]
\centering
\caption{Supplier-capacity sensitivity for the 2025 RO policy. Supplier capacity is in readiness units per month, and completed demand and reservations are in launch-equivalent units. A dagger marks the $\eta=10$ plan, whose planning MIP gap exceeds the $1\%$ reporting threshold.}
\label{tab:v371-supplier-full}
\scriptsize
\setlength{\tabcolsep}{3.5pt}
\begin{tabular}{rrrrrrrl}
\toprule
$\eta$ & Supplier capacity & Gap (\%) & Completed demand & Reserved & Suppliers & Active lanes & Candidates \\
\midrule
$1$ & $1.250$ & $0.193$ & $176.000$ & $195.280$ & $14$ & $14$ & None \\
$1$ & $1.667$ & $0.041$ & $176.000$ & $193.833$ & $10$ & $10$ & None \\
$1$ & $2.500$ & $0.093$ & $176.000$ & $195.332$ & $7$ & $7$ & None \\
$5$ & $1.250$ & $0.106$ & $473.950$ & $473.950$ & $34$ & $39$ & All four \\
$5$ & $1.667$ & $0.185$ & $474.367$ & $474.367$ & $26$ & $32$ & All four \\
$5$ & $2.500$ & $0.372$ & $474.700$ & $474.700$ & $19$ & $22$ & All four \\
$10$ & $1.250$ & $0.419$ & $473.950$ & $473.950$ & $34$ & $39$ & All four \\
$10$ & $1.667$ & $0.682$ & $474.367$ & $474.367$ & $26$ & $32$ & All four \\
$10$ & $2.500$ & $1.543$ & $474.700^{\dagger}$ & $474.700$ & $19$ & $22$ & All four \\
\bottomrule
\end{tabular}
\end{table}

Appendix~\ref{app:completion-bound} derives a completion bound that combines site capacity, initial readiness, and delivery lead times. Only one supplier lies within Alaska's one-month lead-time radius, and doubling supplier capacity raises Alaska's annual completion limit from $21.95$ to $22.70$. The network bound rises from $473.95$ to $474.70$, matching the $0.75$-unit increase at $\eta=5$. In this high-load case, greater supplier throughput mainly consolidates the support network, and the additional completion comes from relieving Alaska's early readiness shortage.

Higher capacity-commitment costs reduce total monthly reservations, while completed demand falls or remains unchanged. Across the year--cost settings in which all three stochastic policies meet the $1\%$ reporting threshold, the objective and completion ordering remains RO, FR, and traditional SAA\@. Figure~\ref{fig:v371-reservation-capacity} shows the reservation response, and Appendix~\ref{app:additional-robustness} reports all 48 feasible solutions and the six gaps above the reporting threshold.

The two unserved-demand penalties distinguish nonassignment from demand left in a site queue at year-end. RO completes more demand and obtains a lower objective than FR in each same-penalty comparison (Table~\ref{tab:penalty-sensitivity}). The reference penalties satisfy $p_k^T=p_k^U$ and $c^B>0$. When $p_k^T\ge p_k^U$ for every $k\in\mathcal K$, optimal recourse has no terminal backlog (Proposition~\ref{prop:terminal-backlog}). Corollary~\ref{cor:terminal} predicts that any such terminal penalty yields the same recourse values, and indeed doubling the reference terminal penalty leaves optimized recourse costs unchanged for each of the eight fixed plans examined. In contrast, lowering the terminal penalty can make unfinished assigned demand economical. Appendix~\ref{app:penalty-sensitivity} reports the corresponding demand dispositions and site queue interpretation.

The reference capacities use the full 2015--2025 panel. Applying the same capacity rule to 2015--2021 records lowers the completion bound from $473.95$ to $292.35$ (Appendix~\ref{app:pre2022-capacity}). On this smaller network, RO still completes more demand and has a lower objective than FR at base load in 2022--2024, and it activates Starbase at base load in 2025. At twice the 2025 demand, FR and RO select the same plan and both complete $292.35$ units, whereas in the reference network FR completes $321.25$ units and RO completes all $352$.

\subsection{Sample size and computational performance}
\label{sec:sample-size}

We assess the scenario count on the 2025 base-load instance with ten independent training replications for each ER-SAA policy at $N\in\{25,50,100\}$. A common $1{,}000$-path validation sample selects one candidate for each $N$, and a separate $1{,}000$-path test sample evaluates it, following the solution-quality approach of \citet{mak1999bounding} and \citet{bayraksan2006quality}. Increasing $N$ from $50$ to $100$ lowers the FR test objective by $0.111$, and the paired $95\%$ confidence interval excludes zero. The corresponding RO difference is below $0.001$, and its interval contains zero. A repeated assessment at $\eta=2$ gives the same pattern. At $N=100$, a planning solve takes $446.7$ seconds on average, and all solves meet the $1\%$ reporting threshold. Appendix~\ref{app:sample-size} reports the replications, statistical bounds, and computing environment.

\section{Conclusions and Future Work}
\label{sec:conclusion}

Launch demand is growing faster than the infrastructure that serves it, and the commitments that determine how much of this demand can be served must be made well in advance. We develop a stochastic optimization model that jointly selects suppliers, transportation lanes, and candidate launch sites and reserves monthly launch capacity. Mission compatibility and timely readiness link these commitments to completed missions, and contextual forecasting with ER-SAA supplies the demand scenarios. Our experiments on U.S. launch records suggest four insights for planners.
\begin{itemize}
    \item \textit{1. Plan with errors that reflect how forecasts have actually performed.} Fitted residuals describe how well today's predictor explains the past, whereas rolling-origin errors describe how well past forecasts anticipated the future. During rapid growth, the latter retain a systematic underprediction that lifts the planning scenarios toward the demand that actually arrives. Our analysis shows that this lift operates entirely through the annual error levels that the scenarios inherit from the historical years. In our evaluations, RO lowers the four-year mean realized net cost by $118.68$ relative to FR and comes within $7.8\%$ of the perfect-information benchmark.

\item \textit{2. Commit beyond the mean, but not beyond the ceiling.} A deterministic plan built on RO's mean demand completes $15.10$ fewer units per year and costs $112.80$ more than the stochastic RO plan. Under-planning by a given margin is also costlier than over-planning by the same margin in $87.5\%$ of symmetric comparisons. Extra reservations stop paying off, however, once the network approaches its throughput ceiling, where an over-planned network can cost more without completing more.

\item \textit{3. Expand terminals cumulatively, and keep feeder arrangements flexible.} Plans first add capacity at established sites and open candidate sites only at higher loads. In every FR and RO plan, a launch site that is open at one demand level stays open at the next, and suppliers are almost always retained, whereas the lanes connecting them to launch sites change frequently. Upstream capacity investments consolidate the support network more than they expand its output (Section~\ref{sec:sensitivity}).

\item \textit{4. Know where the binding constraint lies.} Site capacity, initial readiness, and transportation lead times set a completion ceiling of $473.95$ units in the reference network. When we calibrate established-site capacities on pre-2022 records instead, the ceiling falls to $292.35$, and the 2025 RO plan opens Starbase already at base load rather than at twice that load. The timing of network expansion therefore depends on existing capacity, not only on forecast demand.

\end{itemize}

Our model aggregates upstream support into readiness with fixed lead times, and it evaluates plans with recourse that observes the full annual demand path. Future work can consider a multistage extension in which operating decisions use only the information available in each month, while network choices and monthly capacity commitments remain first-stage decisions, and risk-averse objectives whose value relative to two-stage plans can be bounded as in \citet{yu2025value}. One can also evaluate the scenario construction under stable, declining, and abruptly changing demand, using historically available manifests or licensing information where feasible.

\section*{Acknowledgments} 
The authors thank SpaceX for helpful discussions.

\bibliographystyle{informs2014trsc}
\bibliography{references}

\clearpage
\appendix
\begin{center}{\LARGE\bfseries Appendix}\end{center}
\setcounter{section}{0}\setcounter{figure}{0}\setcounter{table}{0}\setcounter{equation}{0}
\renewcommand{\thesection}{A.\arabic{section}}
\renewcommand{\thefigure}{A.\arabic{figure}}
\renewcommand{\thetable}{A.\arabic{table}}
\renewcommand{\theequation}{A.\arabic{equation}}
\renewcommand{\theHsection}{app.\arabic{section}}
\renewcommand{\theHfigure}{app.\arabic{figure}}
\renewcommand{\theHtable}{app.\arabic{table}}
\renewcommand{\theHequation}{app.\arabic{equation}}

\section{Proofs of Analytical Results}
\label{app:proofs}

This section proves the results stated in Sections~\ref{sec:model} and~\ref{sec:contextual}.

\begin{proof}[Proof of Proposition~\ref{prop:convexity}.]
Fix $v\in\mathcal V$. In $\mathcal Y(v;D)$, the demand path appears only on the right-hand sides of Constraints~\eqref{eq:demand-balance} and~\eqref{eq:assignment-link}, and it enters them linearly because $w$ is fixed. The objective coefficients and the constraint matrix do not depend on $D$. For every $D\ge0$, the solution with $b=D$, $a=q=h=x=0$, and $g_{\ell t}=\bar g_\ell$ is feasible. Constraints~\eqref{eq:launch-capacity} give $q_{k\ell t}\le s_{\ell t}$, and every cost coefficient in \eqref{eq:operating-cost} other than $c^L_\ell-R_k$ is nonnegative. Hence $C_2(o)\ge-\sum_{\ell\in\mathcal L}\sum_{t\in\mathcal T}\max_{k\in\mathcal K_\ell}(R_k-c^L_\ell)^+s_{\ell t}$, and $\Phi(v;D)$ is finite. The optimal value of a linear program is a convex and piecewise linear function of its right-hand side on the set where it is finite \citep{shapiro2021stochastic}, and composing this function with an affine map of $D$ preserves both properties. Statement~(a) is Jensen's inequality for the finite distribution $\{(D^r,p_r)\}_{r\in\mathcal R}$. Adding $C_1(v)$ to both sides of~(a) and minimizing over $v\in\mathcal V$ gives~(b), because \eqref{eq:deterministic} with $D=\bar D$ equals $\min_{v\in\mathcal V}\{C_1(v)+\Phi(v;\bar D)\}$. In~(c), the equality holds by the optimality of $\bar v$, the first inequality is~(b), and the second holds because $\bar v$ is feasible in \eqref{eq:master} with its recourse optimized in every scenario.
\end{proof}

\begin{proof}[Proof of Lemma~\ref{lem:ersaa-moments}.]
Summing \eqref{eq:recenter} over $t\in\mathcal T$ cancels the re-centering terms and gives $T\bar e_{y_0^r,k}$, which equals $\sum_{t}e_{y_0^r,kt}$ by \eqref{eq:level-shape}. This proves~(a). For~(b), the year $y_0^r$ is uniform on $\mathcal H_y$, and thus $\mathbb E_{\mathbb Q_y}[\bar e_{y_0^r,k}]=\bar e_{\mathcal H_y,k}$. Fix a month $t$, and let $b$ be the block that contains it and $i=t-(b-1)L\in\{1,\ldots,L\}$ its position within the block. If $y_b$ and $\sigma_b$ denote the year and starting month drawn for block $b$, then $\delta^r_{kt}=e_{y_b,k,s}-\bar e_{y_b,k}$ with $s=1+\bigl((\sigma_b+i-2)\bmod T\bigr)$. Because $\sigma_b$ is uniform on $\mathcal T$ and independent of $y_b$, the month $s$ is uniform on $\mathcal T$ conditional on $y_b$. Hence $\mathbb E_{\mathbb Q_y}[\delta^r_{kt}\mid y_b]=T^{-1}\sum_{s\in\mathcal T}e_{y_b,k,s}-\bar e_{y_b,k}=0$ by \eqref{eq:level-shape}. It follows that $\mathbb E_{\mathbb Q_y}[\delta^r_{kt}]=0$ for every $t$, and taking expectations in \eqref{eq:recenter} gives~(b).
\end{proof}

\begin{proof}[Proof of Proposition~\ref{prop:annual-totals}.]
Summing $\check D^r_{ykt}=\widehat D_{ykt}+\varepsilon^r_{kt}$ over $t$ and applying Lemma~\ref{lem:ersaa-moments}(a) gives the first claim in~(a). All mission classes share the year $y_0^r$, which is uniform on $\mathcal H_y$ and independent of the block draws, and this proves the second claim. Part~(b) follows from $\max\{0,x\}=x+\max\{0,-x\}$, from $\max\{0,-x\}\ge0$, and from Lemma~\ref{lem:ersaa-moments}(b). For~(c), FR and RO share the forecast $\widehat D_y$ and the year $y_0^r$. Applying~(a) to each construction and subtracting gives the identity, and taking expectations over the uniform draw of $y_0^r$ gives the expected difference.
\end{proof}

\section{Data Sources and Reference Parameters}
\label{app:parameter-justification}

Table~\ref{tab:provenance} summarizes the data sources, and Tables~\ref{tab:v375-launch-parameters} and~\ref{tab:v375-common-parameters} report the exact numerical reference settings.

We collect Launch Library 2 records for U.S. launch locations over 2015--2025 and exclude suborbital launches. We remove duplicate launch identifiers and assign each record to a calendar month using its scheduled launch date (\texttt{net}). The demand panel counts every retained record, including failures and partial failures, as one unit of launch activity. We map orbit labels to the mission classes in Appendix~\ref{app:compatibility}, and unrecognized or missing labels enter the default group. The retained snapshot and aggregation procedure define the demand series in the experiments. The original acquisition timestamp and request log are not available.

For each established site $\ell$, let $m_\ell^{\max}$ be its maximum monthly launch count in the full 2015--2025 panel. We set $\bar S_\ell=\max\{3,\lceil1.25m_\ell^{\max}\rceil\}$. The observed peaks for Cape, KSC, Vandenberg, and Wallops are $9$, $4$, $8$, and $1$, yielding monthly reference capacities of $12$, $5$, $10$, and $3$. We set candidate capacities to $2$ for Alaska, $2$ for PMRF, $6$ for Starbase, and $2$ for Spaceport America as reference planning assumptions. All eight capacities are fixed across planning years and demand multipliers. Appendix~\ref{app:pre2022-capacity} applies the same rule to the 2015--2021 panel.

\footnotesize
\begin{longtable}{>{\raggedright\arraybackslash}p{0.19\textwidth}>{\raggedright\arraybackslash}p{0.36\textwidth}>{\raggedright\arraybackslash}p{0.37\textwidth}}
\caption{Data sources for the reference instance. Tables~\ref{tab:v375-launch-parameters} and~\ref{tab:v375-common-parameters} report capacities, costs, values, and penalties.}\label{tab:provenance}\\
\toprule
Item & Reference setting & Source or basis\\
\midrule
\endfirsthead
\toprule
Item & Reference setting & Source or basis\\
\midrule
\endhead
Demand panel & Monthly U.S. launches in five mission classes, 2015--2025 & Launch Library 2 records \citep{spacedevs2026ll2}\\
Supplier regions & 45 metropolitan or combined regions & NASA supplier locations; Census business and geographic data \citep{nasa2019suppliers,census2019cbp,census2020geo,census2020tiger}\\
launch sites & Four established and four candidate sites & Public launch-site locations and documented capabilities\\
Compatibility & Five mission classes by eight launch sites (Table~\ref{tab:compatibility-matrix}) & Orbital geography and documented launches \citep{sld452022southerly,nasa2013ladee,nasa2024wallopshandbook}\\
\bottomrule
\end{longtable}
\normalsize

\begin{table}[htbp!]
\centering
\caption{Launch-site reference parameters. Capacity is in launch-equivalent units per month. Costs (in normalized units) are charged per activated site, per reserved unit-month, and per completed demand unit, respectively.}
\label{tab:v375-launch-parameters}
\small
\begin{tabular}{llrrrr}
\toprule
Site & Status & Capacity & \shortstack{Activation\\cost} & \shortstack{Capacity-commitment\\cost} & \shortstack{Launch operating\\cost} \\
\midrule
Cape & Established & $12$ & $0.00$ & $0.65$ & $3.00$ \\
KSC & Established & $5$ & $0.00$ & $0.65$ & $3.00$ \\
Vandenberg & Established & $10$ & $0.00$ & $0.65$ & $3.00$ \\
Wallops & Established & $3$ & $0.00$ & $0.80$ & $3.60$ \\
Alaska & Candidate & $2$ & $4.00$ & $0.90$ & $4.20$ \\
PMRF & Candidate & $2$ & $4.00$ & $0.90$ & $4.20$ \\
Starbase & Candidate & $6$ & $6.00$ & $0.85$ & $4.00$ \\
Spaceport America & Candidate & $2$ & $5.00$ & $0.85$ & $4.80$ \\
\bottomrule
\end{tabular}
\end{table}

\begin{table}[htbp!]
\centering
\caption{Common numerical reference settings and formulas. Capacities and inventory are in readiness units, and costs, values, and penalties are in normalized units.}
\label{tab:v375-common-parameters}
\footnotesize
\setlength{\tabcolsep}{3.5pt}
\begin{tabular}{>{\raggedright\arraybackslash}p{0.22\linewidth}>{\raggedright\arraybackslash}p{0.27\linewidth}>{\raggedright\arraybackslash}p{0.14\linewidth}>{\raggedright\arraybackslash}p{0.29\linewidth}}
\toprule
Parameter & Reference value / formula & Unit & Basis \\
\midrule
Supplier capacity & $1.25=5/4$ & per month & 95th percentile of pre-2022 monthly demand, divided among four suppliers \\
Supplier activation charge & $3.48$ & per year & Normalized fixed charge, common to all suppliers \\
Lane capacity & $\bar U_{j\ell}=\min\{\bar H_j,\bar S_\ell\}$ & per month & Endpoint-derived; equals $1.25$ at reference capacities \\
Readiness shipment cost & $0.25+0.18d_{j\ell}/1000$ & per readiness unit & Great-circle distance $d_{j\ell}$ in miles \\
Lane activation charge & $0.10+0.04d_{j\ell}/1000$ & per year & Great-circle distance $d_{j\ell}$ in miles \\
Transportation lead time & $1$ if $d_{j\ell}\le1500$; $2$ otherwise & months & Distance threshold of 1,500 miles \\
Completed-demand value & $10\times(1.00,1.15,1.10,1.15,1.25)$ & per completed unit & Mission order: LEO, GTO/GEO, Polar/SSO, MEO, deep-space/other \\
Unassigned-demand and terminal-backlog penalties & $2\times(1.00,1.15,1.10,1.10,1.20)$ & per unserved unit & Same mission order \\
Backlog holding cost & $0.25$ & per unit-month & Charged on assigned backlog \\
Initial readiness inventory & $0.35\bar S_\ell$ & units & Same fraction for all sites \\
\bottomrule
\end{tabular}
\end{table}

\section{Predictor Selection}
\label{app:predictor-selection}

We select the predictor family using data through 2021 and outer validation years 2019--2021. Table~\ref{tab:v375-predictor} reports the original comparison of four regression specifications and two seasonal benchmarks, followed by exploratory feature additions to the selected predictor.

Mission-specific ridge estimates separate coefficients for each mission class using the features in \eqref{eq:predictor}. Pooled ridge uses mission-class fixed effects and common coefficients for the numerical features. Internal-context pooled ridge adds lagged national total demand and mission shares to the pooled specification. External-context ridge additionally includes $\log(1+E_{y-3})$, where $E_{y-3}$ is national annual average private-sector employment in aerospace product and parts manufacturing (NAICS 3364) from the Quarterly Census of Employment and Wages (QCEW) \citep{blsqcew}.

We retain mission-specific ridge, the best-performing specification among the original regression candidates, which also includes a time index and recent demand explicitly. The three-year seasonal mean has a lower primary score (0.6647 versus 0.6917), while seasonal naive has lower aggregate weighted absolute percentage error (WAPE)\@. We subsequently examine additional features within the mission-specific ridge specification: (i) lagged national demand and mission shares and (ii) QCEW aerospace employment levels, employment growth, and establishment counts with a three-year lag. These exploratory comparisons use the same 2019--2021 validation origins, and Table~\ref{tab:v375-predictor} reports them separately. Adding internal demand features changes the primary score only slightly (0.6888 versus 0.6917), while none of the QCEW additions lowers it. All reported ER-SAA experiments use the originally selected predictor.

\begin{table}[htbp!]
\centering
\caption{Predictor validation on 2019--2021. The primary score is the equal-mission mean of absolute annual error divided by realized annual demand (denominator at least one), and aggregate WAPE is averaged across years. Lower is better. The first six rows are the original candidates, and the remaining rows are exploratory feature additions evaluated afterward. Bold identifies the selected regression specification. Rows marked $^{*}$ use currently published QCEW data as a retrospective proxy for the releases available at each origin.}
\label{tab:v375-predictor}
\small
\begin{tabular}{lrr}
\toprule
Predictor & Primary score & Aggregate WAPE \\
\midrule
\textbf{Mission-specific ridge} & $0.6917$ & $1.0445$ \\
External-context ridge$^{*}$ & $0.8160$ & $1.1156$ \\
Internal-context pooled ridge & $0.9082$ & $1.1285$ \\
Pooled ridge & $0.9079$ & $1.1294$ \\

Three-year seasonal mean & $0.6647$ & $1.0511$ \\
Seasonal naive & $0.7571$ & $0.9458$ \\

+ Internal demand context & $0.6888$ & $1.0444$ \\
+ QCEW employment level$^{*}$ & $0.7422$ & $1.0646$ \\
+ Internal + QCEW employment$^{*}$ & $0.7351$ & $1.0654$ \\
+ QCEW establishments$^{*}$ & $0.7160$ & $1.0454$ \\
+ QCEW employment growth$^{*}$ & $0.7846$ & $1.0712$ \\
\bottomrule
\end{tabular}
\end{table}

\paragraph{Implementation of the contextual forecast.}
Table~\ref{tab:implementation-windows} reports the rolling training and tuning windows. For each mission, we standardize the time index, sine, cosine, demand in the preceding month, and demand in the same month of the preceding year using the training mean and population standard deviation. We replace scales below $10^{-8}$ by one. We leave the response unstandardized and the constant term unpenalized. The fit minimizes the sum of squared errors plus $\alpha$ times the squared slope coefficients. Estimation starts in January 2016, and the 2015 records supply the preceding-month and preceding-year inputs for 2016.

For forecast year $y'$, the candidates are $\alpha\in\{0.01,0.1,1,10,100\}$. We select the penalty with the lowest mean annual WAPE over origins $\max(2018,y'-4),\ldots,y'-1$. WAPE sums absolute mission--month errors and divides by total annual demand, with denominator at least one. Ties select the smaller penalty. The earliest feasible origin, 2018, uses the prespecified fallback $\alpha=1$. All missions use the selected penalty with separately fitted coefficients. FR uses nonnegative in-sample fitted values with observed demand inputs. Current-year and RO predictions use the forecast for the preceding month recursively and truncate each prediction at zero.

\begin{table}[htbp!]
\centering
\caption{Forecast and error windows used in the experiments. Training starts in January 2016 and includes every month through the listed end year. The 2015 records supply only lagged inputs. The ridge-penalty parameter is $\alpha$, and the last column gives the common FR/RO error years for each planning year.}
\label{tab:implementation-windows}
\small
\begin{tabular}{rrrrl}
\toprule
Forecast year & Training end & $\alpha$ & Inner validation years & Error years \\
\midrule
$2018$ & $2017$ & $1$ & -- & -- \\
$2019$ & $2018$ & $100$ & $2018$ & -- \\
$2020$ & $2019$ & $100$ & $2018$--$2019$ & -- \\
$2021$ & $2020$ & $100$ & $2018$--$2020$ & -- \\
$2022$ & $2021$ & $100$ & $2018$--$2021$ & $2018$--$2021$ \\
$2023$ & $2022$ & $10$ & $2019$--$2022$ & $2018$--$2022$ \\
$2024$ & $2023$ & $0.01$ & $2020$--$2023$ & $2018$--$2023$ \\
$2025$ & $2024$ & $0.01$ & $2021$--$2024$ & $2019$--$2024$ \\
\bottomrule
\end{tabular}
\end{table}

\section{Mission Aggregation and Site Compatibility}
\label{app:compatibility}

We construct the five mission classes from the public orbit labels in Launch Library 2 using the mapping in Table~\ref{tab:mission-mapping}. The grouping is intentionally coarse. It retains the orbital distinctions relevant to launch-site admissibility without treating public labels as a complete orbital-element classification. Table~\ref{tab:compatibility-matrix} reports the corresponding assignment restrictions. Labels not assigned to a specialized group enter the broad LEO mid-inclination/default group.

\begin{table}[htbp!]
\centering
\caption{Mapping from Launch Library 2 orbit labels to mission classes.}
\label{tab:mission-mapping}
\small
\begin{tabular}{lp{0.63\textwidth}}
\toprule
Mission class & Launch Library 2 orbit labels\\
\midrule
GTO/GEO & GTO, Direct-GEO, GSO, Super-GTO\\
Polar/SSO & SSO, PO\\
MEO/navigation & MEO\\
Deep-space/other & LO, L1-point, L2, Mars, Asteroid, Helio-N/A, HEO, Elliptical\\
LEO mid-inclination & All remaining low-/mid-inclination or default LEO-like labels\\
\bottomrule
\end{tabular}
\end{table}

\begin{table}[htbp!]
\centering
\caption{Mission--site admissibility used in the model. The matrix specifies planning-level compatibility restrictions informed by launch geography and documented mission examples. A value of one permits assignment, and zero excludes it.}\label{tab:compatibility-matrix}
\small
\begin{tabular}{lrrrrrrrr}
\toprule
Mission class & Cape & KSC & Vandenberg & Wallops & Alaska & PMRF & Starbase & Spaceport America\\
\midrule
LEO mid-inclination & $1$&$1$&$1$&$1$&$1$&$1$&$1$&$1$\\
GTO/GEO & $1$&$1$&$0$&$1$&$0$&$0$&$1$&$0$\\
Polar/SSO & $1$&$1$&$1$&$1$&$1$&$1$&$0$&$0$\\
MEO/navigation & $1$&$1$&$1$&$1$&$0$&$0$&$1$&$0$\\
Deep-space/other & $1$&$1$&$1$&$1$&$0$&$0$&$1$&$0$\\
\bottomrule
\end{tabular}
\end{table}

\section{Historical-Error and Scenario Diagnostics}
\label{app:scenario-diagnostics}

We compare block lengths for within-year recombination on the archived historical errors available at each planning date. We consider monthly, quarterly, and half-year blocks, $L\in\{1,3,6\}$, each allowing at least two blocks within the 12-month horizon. A 12-month block yields only one block and does not provide within-year recombination. For an error array $e_{nkt}$ indexed by path $n$, mission class $k$, and month $t$, let $\zeta_{nt}=\sum_k e_{nkt}$ be the total monthly error. Its lag-$\Delta t$ correlation is the pooled Pearson correlation
\begin{equation}
 \begin{aligned}
\rho_{\Delta t}(e)={}&\operatorname{Corr}\!\left(
 (\zeta_{nt})_{n,\,1\leq t\leq T-\Delta t},\right.\\
&\left. (\zeta_{n,t+\Delta t})_{n,\,1\leq t\leq T-\Delta t}\right),
 \qquad \Delta t\in\{1,3,6\}.
\end{aligned}
 \label{eq:within-path-lag}
\end{equation}
Each pair lies within the same annual path, and no pair connects different years or generated scenarios. We apply the same definition to historical and generated errors. The dependence score sums the root-mean-square error of these three lag correlations and that of the ten distinct cross-mission correlations. Cross-mission correlations pool observations over paths and months. We omit undefined correlations from the corresponding error calculation.

For each candidate length $L$, the diagnostic uses $1{,}000$ error paths before demand projection, with seed $360625+y+L$. The 2022-origin score uses only errors available before 2022. The all-origin score averages over four planning years and both error constructions. Among the multi-block lengths considered, six months has the lowest dependence score (Table~\ref{tab:v375-block}).

\begin{table}[htbp!]
\centering
\caption{Block-length diagnostics for within-year recombination. The candidate lengths allow at least two blocks per annual path. Lower scores indicate smaller discrepancies from the archived lag and cross-mission correlations. Bold identifies the selected length.}
\label{tab:v375-block}
\small
\begin{tabular}{rrrr}
\toprule
Block length (months) & All-origin score & 2022-origin score & Blocks per annual path \\
\midrule
$1$ & $0.102518$ & $0.116590$ & $12$ \\
$3$ & $0.087223$ & $0.125786$ & $4$ \\
$\mathbf{6}$ & $\mathbf{0.064391}$ & $\mathbf{0.081585}$ & $2$ \\
\bottomrule
\end{tabular}
\end{table}

The main samples use $N=100$ and the PCG64 generator, with seed $360625+y$ for FR and RO and $360625+10000+y$ for traditional SAA\@. FR and RO share their draws of annual-average years, block years, and starting months. Appendix~\ref{app:sample-size} assesses the scenario count using independent simulation streams.

Table~\ref{tab:scenario-shape-diagnostics} reports the diagnostics for the eight FR and RO planning samples, before and after projection. We define post-projection errors as $\varepsilon^{r,+}=\Pi_+(\widehat D_y+\varepsilon^r)-\widehat D_y$ to describe the final nonnegative planning inputs relative to the current forecast. We compare each sample with its corresponding archived errors. Before projection, re-centering fixes each path's annual error total at that of the year selected for the annual average. The annual standard deviation therefore reflects the sampling frequencies of these years rather than the arrangement of monthly blocks.

\begin{table}[htbp!]
\centering
\caption{Diagnostics of the eight $N=100$ planning samples relative to their historical error archives. Before and after refer to nonnegativity projection.}
\label{tab:scenario-shape-diagnostics}
\small
\setlength{\tabcolsep}{4.8pt}
\begin{tabular}{rlrrrrrr}
\toprule
& & \multicolumn{2}{c}{Annual-error SD ratio} & \multicolumn{2}{c}{Lag-correlation RMSE} & \multicolumn{2}{c}{Cross-mission RMSE} \\
\cmidrule(lr){3-4}\cmidrule(lr){5-6}\cmidrule(lr){7-8}
Year & Policy & Before & After & Before & After & Before & After \\
\midrule
2022 & FR & $0.983$ & $0.893$ & $0.095$ & $0.108$ & $0.028$ & $0.041$ \\
2022 & RO & $0.997$ & $0.889$ & $0.068$ & $0.067$ & $0.023$ & $0.043$ \\
2023 & FR & $0.979$ & $0.890$ & $0.073$ & $0.121$ & $0.027$ & $0.037$ \\
2023 & RO & $0.979$ & $0.911$ & $0.060$ & $0.070$ & $0.022$ & $0.034$ \\
2024 & FR & $0.988$ & $0.922$ & $0.042$ & $0.036$ & $0.031$ & $0.033$ \\
2024 & RO & $1.069$ & $1.008$ & $0.028$ & $0.018$ & $0.039$ & $0.035$ \\
2025 & FR & $1.001$ & $0.934$ & $0.033$ & $0.050$ & $0.024$ & $0.034$ \\
2025 & RO & $1.010$ & $0.955$ & $0.033$ & $0.061$ & $0.025$ & $0.023$ \\
\bottomrule
\end{tabular}
\par\smallskip
\begin{minipage}{.96\linewidth}\footnotesize
\textit{Notes.} The standard-deviation ratio compares annual error totals summed over all missions and months, using empirical-distribution weights. Lag correlations use \eqref{eq:within-path-lag}, and cross-mission RMSE compares the ten distinct mission pairs. FR and RO denote the two error constructions.
\end{minipage}
\end{table}

Projection changes the dispersion as well as the mean. For 2022 RO, the annual-error standard-deviation ratio decreases from $0.997$ before projection to $0.889$ afterward. Table~\ref{tab:v375-clipping} reports the share of negative mission--month cells and the increase in mean annual demand. The latter is $11.53\%$ for 2022 RO and below $1\%$ for both FR and RO in 2025.

\begin{table}[htbp!]
\centering
\caption{Nonnegativity-projection diagnostic. For each policy, the first column is the share of negative mission--month cells before projection, and the second is the percentage increase in mean annual demand after setting negative values to zero.}
\label{tab:v375-clipping}
\small
\setlength{\tabcolsep}{4.0pt}
\begin{tabular}{r rr rr rr}
\toprule
& \multicolumn{2}{c}{Traditional SAA} & \multicolumn{2}{c}{FR-ER-SAA} & \multicolumn{2}{c}{RO-ER-SAA} \\
\cmidrule(lr){2-3}\cmidrule(lr){4-5}\cmidrule(lr){6-7}
Origin & Neg. cells & Mean increase & Neg. cells & Mean increase & Neg. cells & Mean increase \\
\midrule
$2022$ & $27.70\%$ & $7.20\%$ & $26.18\%$ & $6.23\%$ & $29.85\%$ & $11.53\%$ \\
$2023$ & $24.83\%$ & $6.50\%$ & $20.92\%$ & $4.07\%$ & $22.07\%$ & $4.65\%$ \\
$2024$ & $23.45\%$ & $6.18\%$ & $16.08\%$ & $1.57\%$ & $14.62\%$ & $1.71\%$ \\
$2025$ & $24.33\%$ & $5.49\%$ & $12.23\%$ & $0.91\%$ & $9.57\%$ & $0.68\%$ \\
\bottomrule
\end{tabular}
\end{table}

\section{Replicated Sample-Size Assessment}
\label{app:sample-size}

For each ER-SAA policy, we hold the 2025 demand forecast and historical-error archive fixed. Ten independent training streams provide nested samples of $25$, $50$, and $100$ annual paths. A common independent validation sample of $1{,}000$ paths evaluates all thirty candidates within a policy and selects the lowest-cost candidate at each $N$. A second independent sample of $1{,}000$ paths evaluates the three selected candidates. First-stage decisions remain fixed in every evaluation, and only recourse adapts. FR and RO share random-draw indices but retain different error values. We therefore compare sample sizes within each policy.

Table~\ref{tab:sample-size-results} distinguishes the test performance of the selected candidate from the variability across all ten training replications. We measure objective standard deviations on the common validation sample, and they do not represent confidence intervals for the test mean. Reservation standard deviations describe variation in total reserved capacity, not in supplier or lane identities. Smaller samples already produce similar selected-candidate means. Relative to $N=50$, $N=100$ reduces the objective standard deviation for both policies and the reservation standard deviation for FR, whereas the RO reservation standard deviation rises slightly.

\begin{table}[htbp!]
\centering
\caption{Sample-size results for the 2025 base-load instance. Standard deviations are across ten candidate solutions, and test means describe the validation-selected candidate. Objective quantities are in normalized model units, completed demand and reservations are in launch-equivalent units, and time is in seconds.}
\label{tab:sample-size-results}
\small
\setlength{\tabcolsep}{4pt}
\begin{tabular}{lrrrrrr}
\toprule
& & \multicolumn{2}{c}{Test mean} & \multicolumn{2}{c}{Replication SD} & Mean time \\
\cmidrule(lr){3-4}\cmidrule(lr){5-6}
Policy & $N$ & Objective value & Completed demand & Objective & Reservation & (s) \\
\midrule
FR-ER-SAA & $25$ & $-900.39$ & $149.37$ & $0.818$ & $1.557$ & $188.3$ \\
FR-ER-SAA & $50$ & $-900.86$ & $149.42$ & $0.371$ & $1.171$ & $203.4$ \\
FR-ER-SAA & $100$ & $-900.97$ & $149.45$ & $0.105$ & $0.003$ & $546.1$ \\
RO-ER-SAA & $25$ & $-1{,}044.08$ & $174.80$ & $1.950$ & $2.080$ & $19.5$ \\
RO-ER-SAA & $50$ & $-1{,}044.11$ & $174.80$ & $0.175$ & $0.128$ & $100.6$ \\
RO-ER-SAA & $100$ & $-1{,}044.11$ & $174.82$ & $0.091$ & $0.168$ & $347.3$ \\
\bottomrule
\end{tabular}
\end{table}

Paired differences $J_N-J_{100}$ on the common test sample (95\% confidence intervals) are $0.580$ $[0.440,\ 0.721]$ at $N=25$ and $0.111$ $[0.036,\ 0.185]$ at $N=50$ for FR, and $0.030$ $[-0.027,\ 0.087]$ and $-0.0004$ $[-0.060,\ 0.059]$ for RO, respectively. The intervals use paired Student-$t$ quantiles with $999$ degrees of freedom and measure simulation uncertainty conditional on the selected designs. Differences are below $0.07\%$ of the absolute $N=100$ test-objective mean. The RO intervals contain zero, while the FR intervals favor $N=100$.

Of the 60 planning solves, 56 reach the $0.2\%$ MIP-gap target and all meet the $1\%$ reporting threshold. Table~\ref{tab:sample-size-results} reports the mean computing times, which exclude scenario generation, validation, and test evaluation.

We repeat the comparison at $\eta=2$ with five training replications per policy at $N\in\{50,100\}$ and the same evaluation procedure. The paired differences $J_{50}-J_{100}$ are $0.243$ $[0.139,\ 0.347]$ for FR and $0.038$ $[-0.011,\ 0.086]$ for RO\@. The reservation standard deviation falls from $3.569$ to $0.632$ for FR and changes from $2.896$ to $2.911$ for RO\@. All 20 solves reach the $0.2\%$ MIP-gap target, with a mean time of $461.5$ seconds at $N=100$.

For policy $P$'s fitted generator, we write $\nu_P(v)$ for the expected cost of feasible plan $v$ and $\nu_P^*=\min_v \nu_P(v)$. In training replication $m$, let $\hat\nu_{PNm}$ be the exact SAA optimum and $\underline\nu_{PNm}$ its solver lower bound. Then $\underline\nu_{PNm}\le\hat\nu_{PNm}$ and $\mathbb E[\hat\nu_{PNm}]\le\nu_P^*$ \citep{mak1999bounding}. We average solver bounds over the $M=10$ replications to obtain $\widehat{\mathrm{LB}}_{PN}=M^{-1}\sum_{m=1}^{M}\underline\nu_{PNm}$ and use the independent test mean $\widehat{\mathrm{UB}}_{PN}$ for the selected feasible plan. Table~\ref{tab:sample-size-bounds} reports the estimated difference $\widehat{\mathrm{UB}}_{PN}-\widehat{\mathrm{LB}}_{PN}$.

We construct an approximate $95\%$ upper confidence limit on the optimality gap by subtracting a one-sided $97.5\%$ lower Student-$t$ endpoint for $\mathbb E[\underline\nu_{PNm}]$ from the corresponding upper endpoint for the selected plan's expected cost. The endpoints use $9$ and $999$ degrees of freedom, respectively. Their Bonferroni combination does not require independence between the two estimators.

\begin{table}[htbp!]
\centering
\caption{Simulation-based solution-quality estimates for the 2025 base-load instance under the fitted scenario generators. The estimate $\widehat{\mathrm{LB}}$ averages SAA solver lower bounds from ten replications, and $\widehat{\mathrm{UB}}$ estimates the validation-selected plan's expected cost on an independent test sample. The last column gives an approximate $95\%$ upper confidence limit on the optimality gap. All values are in normalized objective units.}
\label{tab:sample-size-bounds}
\scriptsize
\begin{tabular}{lrrrrrrr}
\toprule
Policy & $N$ & $\widehat{\mathrm{LB}}$ & SE$(\widehat{\mathrm{LB}})$ & $\widehat{\mathrm{UB}}$ & SE$(\widehat{\mathrm{UB}})$ & $\widehat{\mathrm{UB}}-\widehat{\mathrm{LB}}$ & $95\%$ upper limit \\
\midrule
FR-ER-SAA & $25$ & $-897.67$ & $5.01$ & $-900.39$ & $2.00$ & $-2.72$ & $12.54$ \\
FR-ER-SAA & $50$ & $-897.39$ & $2.65$ & $-900.86$ & $2.01$ & $-3.47$ & $6.48$ \\
FR-ER-SAA & $100$ & $-898.80$ & $2.18$ & $-900.97$ & $2.01$ & $-2.17$ & $6.71$ \\
RO-ER-SAA & $25$ & $-1{,}044.03$ & $9.99$ & $-1{,}044.08$ & $4.10$ & $-0.06$ & $30.59$ \\
RO-ER-SAA & $50$ & $-1{,}043.40$ & $4.32$ & $-1{,}044.11$ & $4.09$ & $-0.71$ & $17.08$ \\
RO-ER-SAA & $100$ & $-1{,}043.14$ & $3.56$ & $-1{,}044.11$ & $4.10$ & $-0.98$ & $15.12$ \\
\bottomrule
\end{tabular}
\par\smallskip
\begin{minipage}{.96\linewidth}\footnotesize
\textit{Notes.} Finite-sample differences $\widehat{\mathrm{UB}}-\widehat{\mathrm{LB}}$ can be negative, whereas the true optimality gap is nonnegative. The last column is an approximate upper confidence limit, not a MIP gap. Differences are computed before rounding.
\end{minipage}
\end{table}

\section{Scenario-Mean Control}
\label{app:ro-mean-control}

RO-mean uses the element-wise mean of the 100 nonnegative RO scenarios defined in Section~\ref{sec:base-load-results}. All other model inputs remain unchanged, and all four deterministic planning solves meet the $0.2\%$ MIP-gap target. Table~\ref{tab:ro-mean-realized} reports fixed-plan performance on realized annual demand. RO-mean improves on the contextual point policy in every year but completes less demand and has a higher objective than RO\@.
\begin{table}[htbp!]
\centering
\caption{Realized-path performance of the deterministic RO-mean control at base load. Demand and capacity are in launch-equivalent units, and objective values are in normalized units. Bold entries identify the highest completion, lowest unassigned demand, and lowest objective within each year.}
\label{tab:ro-mean-realized}
\small
\begin{tabular}{rlrrrr}
\toprule
Year & Policy & Reserved & Completed & Unassigned & Objective value \\
\midrule
$2022$ & Contextual point & $35.82$ & $35.82$ & $40.18$ & $-164.99$ \\
 & RO-mean & $41.70$ & $41.70$ & $34.30$ & $-211.76$ \\
 & RO-ER-SAA & $52.14$ & $\mathbf{51.75}$ & $\mathbf{24.25}$ & $\mathbf{-294.85}$ \\
\addlinespace
$2023$ & Contextual point & $62.94$ & $62.94$ & $43.06$ & $-326.15$ \\
 & RO-mean & $75.03$ & $75.03$ & $30.97$ & $-420.09$ \\
 & RO-ER-SAA & $104.69$ & $\mathbf{103.44}$ & $\mathbf{2.56}$ & $\mathbf{-639.20}$ \\
\addlinespace
$2024$ & Contextual point & $105.13$ & $105.13$ & $35.87$ & $-591.65$ \\
 & RO-mean & $123.46$ & $123.46$ & $17.54$ & $-730.77$ \\
 & RO-ER-SAA & $148.14$ & $\mathbf{140.79}$ & $\mathbf{0.21}$ & $\mathbf{-859.53}$ \\
\addlinespace
$2025$ & Contextual point & $152.22$ & $152.22$ & $23.78$ & $-876.17$ \\
 & RO-mean & $174.90$ & $171.40$ & $4.60$ & $-1{,}023.05$ \\
 & RO-ER-SAA & $195.28$ & $\mathbf{176.00}$ & $\mathbf{0.00}$ & $\mathbf{-1{,}043.27}$ \\
\bottomrule
\end{tabular}
\end{table}

Table~\ref{tab:ro-mean-finite} reports mean objective values after we reoptimize the second-stage operating decisions for both fixed plans on the same 100 RO planning scenarios. Each objective includes first-stage commitment costs. RO has the lower mean objective in every year. These values evaluate approximate plans on the planning sample and are neither exact optimal values nor independent test results. The comparison assesses scenario variation jointly, without separating tail and dependence effects. The common-sample comparison provides a numerical approximation to the value of the stochastic solution for the empirical RO distribution, using the computed mean-demand and stochastic plans \citep{birge1982vss}.
\begin{table}[htbp!]
\centering
\caption{Mean objective values on the common 100-scenario RO planning sample. We reoptimize the second-stage operating decisions for both fixed first-stage plans. A positive difference favors RO, and bold entries identify the lower mean objective.}
\label{tab:ro-mean-finite}
\small
\begin{tabular}{rrrrr}
\toprule
Year & RO-mean & RO-ER-SAA & RO-mean minus RO & RO-mean MIP gap (\%) \\
\midrule
$2022$ & $-226.01$ & $\mathbf{-256.61}$ & $30.60$ & $0.163$ \\
$2023$ & $-411.91$ & $\mathbf{-444.93}$ & $33.02$ & $0.175$ \\
$2024$ & $-675.06$ & $\mathbf{-738.39}$ & $63.33$ & $0.199$ \\
$2025$ & $-992.24$ & $\mathbf{-1{,}044.86}$ & $52.62$ & $0.021$ \\
\bottomrule
\end{tabular}
\end{table}

\section{Proportional Scenario Scaling}
\label{app:mean-scaled-control}

For year $y$, let $\lambda_y=\mu_y^{\mathrm{RO}}/\mu_y^{\mathrm{FR}}$, where $\mu_y^{P}$ is the sample mean annual total across all missions and months in the 100 planning scenarios of policy $P$. The proportional control sets $D_{ykt}^{\mathrm{FR\text{-}scaled},r}=\lambda_yD_{ykt}^{\mathrm{FR},r}$ for every scenario, mission, and month. The factors for 2022--2025 are $1.0761$, $1.1756$, $1.1700$, and $1.1671$. Positive scaling preserves relative profiles and probabilities without further resampling or clipping. It matches RO's annual mean, but not necessarily its mission--month means, and scales absolute standard deviations. The control is therefore calibrated to RO rather than estimated independently.

Table~\ref{tab:mean-scaled-control} reports the plans on the same realized path within each year. FR-scaled meets the $0.2\%$ MIP-gap target in 2023 and 2025. The 2022 and 2024 solves end at $0.208\%$ and $0.210\%$, within the $1\%$ reporting threshold.

\begin{table}[htbp!]
\centering
\caption{FR-scaled control at base load. Scenario mean is the empirical mean of annual demand over the 100 planning scenarios. Bold entries identify the highest completion and lowest objective within each year.}
\label{tab:mean-scaled-control}
\small
\begin{tabular}{rlrrrr}
\toprule
Year & Policy & Scenario mean & Reserved & Completed & Objective value \\
\midrule
$2022$ & FR-ER-SAA & $38.75$ & $46.19$ & $46.19$ & $-250.42$ \\
 & FR-scaled & $41.70$ & $49.70$ & $49.70$ & $-278.91$ \\
 & RO-ER-SAA & $41.70$ & $52.14$ & $\mathbf{51.75}$ & $\mathbf{-294.85}$ \\
\addlinespace
$2023$ & FR-ER-SAA & $63.82$ & $79.25$ & $79.25$ & $-453.65$ \\
 & FR-scaled & $75.03$ & $93.00$ & $93.00$ & $-560.64$ \\
 & RO-ER-SAA & $75.03$ & $104.69$ & $\mathbf{103.44}$ & $\mathbf{-639.20}$ \\
\addlinespace
$2024$ & FR-ER-SAA & $105.52$ & $119.98$ & $119.98$ & $-706.43$ \\
 & FR-scaled & $123.46$ & $141.00$ & $139.40$ & $-848.64$ \\
 & RO-ER-SAA & $123.46$ & $148.14$ & $\mathbf{140.79}$ & $\mathbf{-859.53}$ \\
\addlinespace
$2025$ & FR-ER-SAA & $149.85$ & $161.75$ & $161.75$ & $-951.62$ \\
 & FR-scaled & $174.90$ & $189.25$ & $\mathbf{176.00}$ & $\mathbf{-1{,}049.78}$ \\
 & RO-ER-SAA & $174.90$ & $195.28$ & $\mathbf{176.00}$ & $-1{,}043.27$ \\
\bottomrule
\end{tabular}
\end{table}

The recovery shares reported in Section~\ref{sec:base-load-results} divide the summed FR-scaled improvement over FR by the summed RO improvement over FR. In 2025, FR-scaled saves $7.52$ in first-stage costs and incurs $1.01$ more in operations and logistics, which explains its $6.51$ lower objective.

\section{Whole-Year Scenario Controls}
\label{app:whole-year-controls}

At base load ($\eta=1$), the controls retain the same historical-year sets $\mathcal H_y$, current forecasts, and network parameters. Traditional SAA uses the observed annual demand paths $D_{y'}=(D_{y'kt},\ k\in\mathcal K,\ t\in\mathcal T)^{\mathrm T}$ for $y'\in\mathcal H_y$. For $P\in\{\mathrm{FR},\mathrm{RO}\}$, each archived error path gives
\begin{equation}
\begin{aligned}
 D^{P,(y')}_{ykt}&=\Pi_+\{\widehat D_{ykt}+e^{P,(y'\mid y)}_{kt}\},\\
 &\qquad y'\in\mathcal H_y,\ k\in\mathcal K,\ t\in\mathcal T,
\end{aligned}
 \label{eq:whole-year-support}
\end{equation}
where $e^{P,(y'\mid y)}_{kt}$ denotes $e^{\mathrm{FR},(y'\mid y)}_{kt}$ for $P=\mathrm{FR}$ and $e^{\mathrm{RO},(y')}_{kt}$ for $P=\mathrm{RO}$, which does not depend on $y$, as defined in \eqref{eq:fr-residual} and \eqref{eq:ro-residual}, respectively. All $m_y=|\mathcal H_y|$ historical paths receive equal weight $1/m_y$, with $m_y=4,5,6,6$ for 2022--2025. Using complete paths preserves calendar positions, all mission classes, and annual level--pattern pairs. The controls apply no block resampling, circular shifts, or re-centering.

Each of the twelve controls solves the same planning model as the main experiment. We hold $v$ fixed and re-optimize recourse on realized demand. Table~\ref{tab:whole-year-annual} reports the outcomes and planning gaps. All gaps are below $1\%$, and eleven meet the $0.2\%$ target. The 2025 traditional SAA case has a $0.246\%$ gap.

\begin{table}[htbp!]
\centering
\caption{Whole-year controls on realized annual demand at base load. The count $m_y$ is the number of equally weighted annual paths. The gap describes the planning MIP, not the fixed-plan recourse evaluation. Bold entries identify the best objective and completion within each year.}
\label{tab:whole-year-annual}
\small
\setlength{\tabcolsep}{4pt}
\begin{tabular}{rlrrrrr}
\toprule
Year & Policy & $m_y$ & Objective & Completed & Reserved & Gap (\%) \\
\midrule
2022 & Traditional SAA & $4$ & $-216.56$ & $42.00$ & $42.00$ & $0.183$ \\
 & FR-ER-SAA & $4$ & $-230.14$ & $43.67$ & $43.67$ & $0.181$ \\
 & RO-ER-SAA & $4$ & $\mathbf{-270.31}$ & $\mathbf{48.64}$ & $49.14$ & $0.189$ \\
\addlinespace
2023 & Traditional SAA & $5$ & $-427.99$ & $76.00$ & $76.00$ & $0.196$ \\
 & FR-ER-SAA & $5$ & $-453.56$ & $79.25$ & $79.25$ & $0.133$ \\
 & RO-ER-SAA & $5$ & $\mathbf{-634.35}$ & $\mathbf{102.89}$ & $103.22$ & $0.159$ \\
\addlinespace
2024 & Traditional SAA & $6$ & $-597.72$ & $106.00$ & $106.00$ & $0.069$ \\
 & FR-ER-SAA & $6$ & $-704.97$ & $119.84$ & $119.84$ & $0.028$ \\
 & RO-ER-SAA & $6$ & $\mathbf{-852.09}$ & $\mathbf{140.14}$ & $148.00$ & $0.037$ \\
\addlinespace
2025 & Traditional SAA & $6$ & $-790.28$ & $141.00$ & $141.00$ & $0.246$ \\
 & FR-ER-SAA & $6$ & $-943.60$ & $160.86$ & $161.75$ & $0.172$ \\
 & RO-ER-SAA & $6$ & $\mathbf{-1{,}043.40}$ & $\mathbf{176.00}$ & $195.29$ & $0.194$ \\
\bottomrule
\end{tabular}
\end{table}

RO has lower realized net cost and greater completion than FR and traditional SAA in each year. Relative to block-resampled scenarios, whole-year controls make slightly smaller commitments and complete less demand, increasing four-year mean net cost by $8.00$ for traditional SAA, $7.47$ for FR, and $9.18$ for RO. For RO, $10.77$ in lost completion value and $2.15$ in additional unserved-demand penalties outweigh savings of $0.78$ in first-stage and $2.96$ in operations-and-logistics costs (totals computed before rounding). Because scenario supports and weights both differ, these controls do not isolate a block-length or sample-size effect.

    \section{Capacity Bounds and Parameter Sensitivity}
\label{app:additional-robustness}

\subsection{Reference-network completion bound}
\label{app:completion-bound}
We obtain a completion upper bound by making all sites, suppliers, and lanes available, reserving every site's full monthly capacity, and removing the limits imposed by demand arrivals and mission compatibility. Let $q^{\mathrm{rel}}_{\ell t}$ be total completions at site $\ell$ in month $t$. We maximize $\sum_{\ell,t}q^{\mathrm{rel}}_{\ell t}$ subject to the supplier and lane limits \eqref{eq:supplier-capacity}--\eqref{eq:lane-link} and readiness balances \eqref{eq:inventory-balance}, with $q^{\mathrm{rel}}_{\ell t}$ replacing $\sum_kq_{k\ell t}$, $0\le q^{\mathrm{rel}}_{\ell t}\le\bar S_\ell$, and $g_{\ell0}=0.35\bar S_\ell$. All activation variables equal one, and the objective omits economic costs. This continuous flow problem relaxes the demand-constrained model and therefore gives a throughput upper bound.

The bound is $473.95$ under the reference parameters. It can also be read from the early-month arrival limits. The capacities of the six sites in the contiguous U.S. sum to $38$ per month, giving at most $(11+0.35)\times38=431.30$ completions. Because Alaska has one supplier within the one-month lead-time radius, its first two months can use at most $0.70+1.25$ readiness units, followed by ten months of capacity two, for a total of $21.95$. All routes to PMRF on Kauai, Hawaii, have two-month lead times, giving $0.70+10\times2=20.70$. These site bounds sum to $473.95$. The 2025 RO plan at $\eta=3$ attains that value with compatible missions and the realized demand path. This confirms that the upper bound is attainable in the reference system. The bound depends on the supplier-capacity and initial-inventory assumptions.

\subsection{Capacity-commitment costs}
Of the sixteen year--cost settings, ten have all three stochastic policies within the $1\%$ reporting threshold. Each of the remaining six has two policies within the threshold, and RO has the lower objective and higher completed demand in each available pair. We report these partial comparisons separately from the complete three-policy comparisons.

\begin{figure}[htbp!]
\centering
\includegraphics[width=0.82\linewidth]{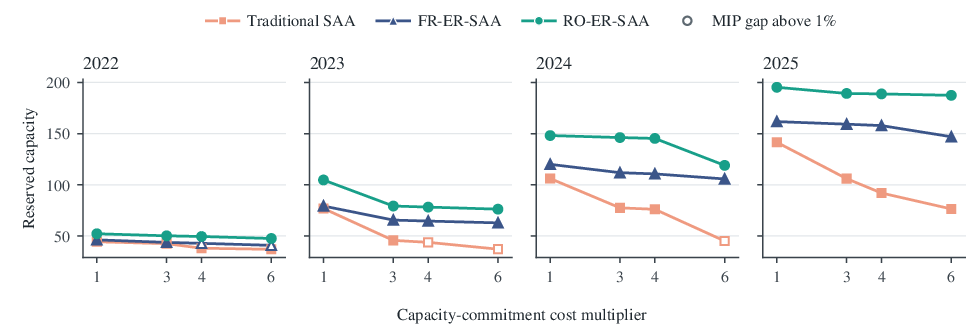}
\caption{Reserved launch capacity, in launch-equivalent units, under alternative capacity-commitment cost multipliers. Filled markers denote planning solutions within the 1\% MIP-gap standard, and hollow markers denote feasible time-limited incumbents with larger final MIP gaps.}
\label{fig:v371-reservation-capacity}
\end{figure}

Higher capacity-commitment costs reduce total monthly reservations in every planning year and policy, but RO keeps the largest reserved quantity throughout the tested range. Figure~\ref{fig:v371-reservation-capacity} plots all 48 feasible incumbent plans, and hollow markers identify the six cases whose final MIP gaps exceed 1\%. For traditional SAA, the gaps are 1.246\% (2022, $3\times$), 1.215\% and 1.718\% (2023, $4\times$ and $6\times$), and 1.597\% (2024, $6\times$). For FR, they are 1.199\% and 2.342\% (2022, $4\times$ and $6\times$).

\subsection{Unserved-demand penalties}
\label{app:penalty-sensitivity}

The focused experiment varies either the unassigned-demand penalty or the terminal-backlog penalty, holding the other fixed. RO has higher completed demand and a lower objective than FR in each same-penalty comparison in Table~\ref{tab:penalty-sensitivity}. By Proposition~\ref{prop:terminal-backlog}, raising $p^T$ from $p^U$ to $2p^U$ leaves the exact recourse value function unchanged. To check this property for the reported plans, we fix eight first-stage designs from the 2023, $\eta=3$, and 2025, $\eta=1$, penalty experiments and evaluate each at both terminal penalties. All sixteen recourse problems are continuous LPs. The paired objectives agree, and terminal backlog is zero to within $10^{-5}$.

\begin{table}[htbp!]
\centering
\caption{Unserved-demand penalty sensitivity on realized demand. Objective differences include advance commitments and optimized recourse costs, in normalized units.}
\label{tab:penalty-sensitivity}
\small
\setlength{\tabcolsep}{3.8pt}
\begin{tabular}{llrrrrrr}
\toprule
Penalty
& Setting
& Scale
& \multicolumn{2}{c}{Completed demand}
& \multicolumn{2}{c}{Reserved capacity}
& Objective difference \\
\cmidrule(lr){4-5}\cmidrule(lr){6-7}\cmidrule(lr){8-8}
& & & FR & RO & FR & RO & FR $-$ RO \\
\midrule
$p^U$ & $2023$, $\eta=3$ & $0.5\times$ & $239.16$ & $299.25$ & $239.16$ & $299.25$ & $394.88$ \\
      &                    & $1\times$ & $239.28$ & $310.31$ & $239.28$ & $310.77$ & $532.43$ \\
      &                    & $2\times$ & $240.35$ & $310.31$ & $240.35$ & $311.51$ & $620.85$ \\
\addlinespace
$p^U$ & $2025$, $\eta=1$ & $0.5\times$ & $161.75$ & $176.00$ & $161.75$ & $195.28$ & $77.45$ \\
      &                    & $1\times$ & $161.75$ & $176.00$ & $161.75$ & $195.28$ & $91.65$ \\
      &                    & $2\times$ & $161.75$ & $176.00$ & $161.75$ & $195.33$ & $113.52$ \\
\addlinespace
$p^T$ & $2023$, $\eta=3$ & $0.5\times$ & $239.28$ & $310.31$ & $239.28$ & $310.77$ & $524.84$ \\
      &                    & $1\times$ & $239.28$ & $310.31$ & $239.28$ & $310.77$ & $532.43$ \\
      &                    & $2\times$ & $239.28$ & $310.31$ & $239.28$ & $310.77$ & $532.43$ \\
\addlinespace
$p^T$ & $2025$, $\eta=1$ & $0.5\times$ & $161.75$ & $176.00$ & $161.75$ & $195.28$ & $91.64$ \\
      &                    & $1\times$ & $161.75$ & $176.00$ & $161.75$ & $195.28$ & $91.65$ \\
      &                    & $2\times$ & $161.75$ & $176.00$ & $161.75$ & $195.28$ & $91.65$ \\
\bottomrule
\end{tabular}

\vspace{0.35em}
\begin{minipage}{0.93\linewidth}
\footnotesize
\textit{Notes.} We vary only one unserved-demand penalty at a time. A positive FR $-$ RO difference favors RO at the same year, demand multiplier, and penalty level. Objective values are not compared across penalty levels because the objective function changes.
\end{minipage}
\end{table}

Table~\ref{tab:penalty-disposition} reports demand disposition in the terminal-penalty experiment. Terminal backlog is numerically zero at or above the reference penalty, but can be positive when $p^T$ is lower. In the 2023, $\eta=3$ case, halving $p^T$ leaves $34.12$ and $7.23$ units of terminal backlog under FR and RO, respectively. Within-year queues followed by completion remain possible at all tested penalty levels.

\begin{table}[htbp!]
\centering
\caption{Demand disposition under the terminal-backlog penalty sensitivity. Values below $10^{-5}$ are displayed as zero. Demand is in launch-equivalent units, and only the terminal penalty is scaled.}
\label{tab:penalty-disposition}
\small
\begin{tabular}{llrrrrr}
\toprule
Setting & Policy & $p^T$ scale & Completed & Unassigned & Terminal backlog & MIP gap (\%)\\
\midrule
$2023$, $\eta=3$ & FR & $0.5\times$ & $239.28$ & $44.60$ & $34.12$ & $0.113$ \\
$2023$, $\eta=3$ & FR & $1\times$ & $239.28$ & $78.72$ & $0.00$ & $0.113$ \\
$2023$, $\eta=3$ & FR & $2\times$ & $239.28$ & $78.72$ & $0.00$ & $0.113$ \\
$2023$, $\eta=3$ & RO & $0.5\times$ & $310.31$ & $0.47$ & $7.23$ & $0.116$ \\
$2023$, $\eta=3$ & RO & $1\times$ & $310.31$ & $7.69$ & $0.00$ & $0.116$ \\
$2023$, $\eta=3$ & RO & $2\times$ & $310.31$ & $7.69$ & $0.00$ & $0.116$ \\
$2025$, $\eta=1$ & FR & $0.5\times$ & $161.75$ & $9.86$ & $4.39$ & $0.161$ \\
$2025$, $\eta=1$ & FR & $1\times$ & $161.75$ & $14.25$ & $0.00$ & $0.163$ \\
$2025$, $\eta=1$ & FR & $2\times$ & $161.75$ & $14.25$ & $0.00$ & $0.163$ \\
$2025$, $\eta=1$ & RO & $0.5\times$ & $176.00$ & $0.00$ & $0.00$ & $0.193$ \\
$2025$, $\eta=1$ & RO & $1\times$ & $176.00$ & $0.00$ & $0.00$ & $0.193$ \\
$2025$, $\eta=1$ & RO & $2\times$ & $176.00$ & $0.00$ & $0.00$ & $0.193$ \\
\bottomrule
\end{tabular}
\end{table}

\subsection{Pre-2022 capacity configuration}
\label{app:pre2022-capacity}

This configuration applies the capacity rule of Appendix~\ref{app:parameter-justification} to the 2015--2021 panel, giving monthly capacities of $4$, $3$, $4$, and $3$ for Cape, KSC, Vandenberg, and Wallops. Initial readiness inventories follow the same $35\%$ rule, and all other inputs are unchanged. The completion bound of Appendix~\ref{app:completion-bound} becomes $292.35$. We solve the five policies at base load in 2022--2025 and at $\eta=2$ in 2025. Of these 25 planning cases, 23 meet the $1\%$ reporting threshold. The exceptions are FR in 2025 at base load ($1.99\%$) and traditional SAA in 2025 at $\eta=2$ ($1.04\%$). At base load in 2022--2024, RO completes $6.87$, $21.14$, and $25.10$ more units than FR and lowers the objective by $52.62$, $164.78$, and $166.12$, respectively. Table~\ref{tab:pre2022-eta2} compares the two networks at $\eta=2$ in 2025.

\begin{table}[htbp!]
\centering
\caption{Realized performance in 2025 at $\eta=2$ under the reference and pre-2022 capacities. Completed demand is in launch-equivalent units, and objective values are in normalized units. The completion bounds are $473.95$ and $292.35$, respectively.}
\label{tab:pre2022-eta2}
\small
\begin{tabular}{lrrrr}
\toprule
& \multicolumn{2}{c}{Reference capacities} & \multicolumn{2}{c}{Pre-2022 capacities} \\
\cmidrule(lr){2-3}\cmidrule(lr){4-5}
Policy & Completed & Objective & Completed & Objective \\
\midrule
Contextual point & $304.45$ & $-1{,}737.33$ & $292.35$ & $-1{,}405.19$ \\
Traditional SAA & $282.17$ & $-1{,}569.14$ & $227.00^{\dagger}$ & $-1{,}024.03^{\dagger}$ \\
FR-ER-SAA & $321.25$ & $-1{,}857.81$ & $292.35$ & $-1{,}399.06$ \\
RO-ER-SAA & $352.00$ & $-2{,}026.82$ & $292.35$ & $-1{,}399.06$ \\
Perfect information & $352.00$ & $-2{,}061.24$ & $292.35$ & $-1{,}403.87$ \\
\bottomrule
\end{tabular}
\par\smallskip
\begin{minipage}{.8\linewidth}\footnotesize
$^{\dagger}$The planning solve ends with a $1.04\%$ MIP gap, above the $1\%$ reporting threshold. On the pre-2022 network, the reported perfect-information plan has a realized net cost of $-1{,}403.87$, and the solver lower bound is $-1{,}406.32$.
\end{minipage}
\end{table}

\section{Additional Mismatch Results}
\label{app:computational-validation}

This section reports cross-policy comparisons and directional asymmetry by realized-demand level, using the below-, near-, and beyond-ceiling groups of Section~\ref{sec:mismatch-results}.

Table~\ref{tab:v375-mismatch-absolute} compares realized objectives and completions across policies, separately from deterioration relative to each policy's matched plan.

\begin{table}[htbp!]
\centering
\caption{Cross-policy RO-ER-SAA comparisons for 360 combinations of year and unequal planning and realized multipliers ($\etaP\neq\etaR$), per comparator. Objective ties are exact and occur only against FR, at planning multipliers of at least four in 2023--2025. We count completion differences below $10^{-6}$ units as ties.}
\label{tab:v375-mismatch-absolute}
\scriptsize
\begin{tabular}{lrrrrrrr}
\toprule
& & \multicolumn{3}{c}{Objective} & \multicolumn{3}{c}{Completed demand} \\
\cmidrule(lr){3-5}\cmidrule(lr){6-8}
Comparison & Cells & RO lower & Tie & RO higher & RO higher & Tie & RO lower \\
\midrule
RO vs. FR & $360$ & $168$ & $144$ & $48$ & $155$ & $205$ & $0$ \\
RO vs. Traditional & $360$ & $297$ & $0$ & $63$ & $205$ & $155$ & $0$ \\
\bottomrule
\end{tabular}
\end{table}

\begin{table}[htbp!]
\centering
\caption{Directional asymmetry by realized-demand regime. Regimes use the ratio of realized annual demand to the $473.95$-unit reference ceiling. Percentages use the pair count in each regime as denominator. Positive $A^J$ and $A^C$ indicate greater under-planning losses.}
\label{tab:v375-frontier-regime}
\small
\begin{tabular}{lrrrrr}
\toprule
Regime & Pairs & \multicolumn{2}{c}{\shortstack{Under-planning worse\\(\% of pairs)}} & Mean $A^J$ & Mean $A^C$ \\
\cmidrule(lr){3-4}
& & Net cost & Completion & & \\
\midrule
Below ($<0.85$) & $45$ & $100.0\%$ & $100.0\%$ & $1{,}323.62$ & $173.05$ \\
Near ($0.85$--$1.15$) & $54$ & $100.0\%$ & $100.0\%$ & $1{,}567.14$ & $219.62$ \\
Beyond ($>1.15$) & $141$ & $78.7\%$ & $62.4\%$ & $604.10$ & $91.10$ \\
\bottomrule
\end{tabular}
\end{table}

\end{document}